# Constructive generation of strict codensity presentations for monads

Jana K. Nickel

December 4, 2026

### Abstract

Codensity monads are a central tool in mathematics and theoretical computer science, having a wide range of applications in various areas, including mechanized reasoning and type theory, semantics, and automata theory, for instance. Recent work [LWMU26a] establishes a unified setting for presenting monads as codensity monads by combining the category-theoretic concepts of density and duality. We strengthen their main theorem by providing a strict equality of monads rather than a mere isomorphism. Furthermore, we present two purely constructive proofs of the result, giving rise to an explicit pointwise right Kan extension which induces the desired codensity monad.

## Contents

## 1 Introduction

### 1.1 Context and prior work

Codensity monads form a fundamental mathematical tool in the category-theoretic foundations of theoretical computer science and have applications in many different contexts, such as mechanized theorem provers and type theory, categorical semantics and functional programming, as well as automata theory.

In the recent paper [LWMU26a], the authors develop a unified category-theoretic approach for the presentation of monads as codensity monads, see [LWMU26a, Theorem 3.2]. Their idea is to combine density and duality, by relating the presenting functor with an appropriate dense functor of a *codensity setting* [LWMU26a, Definition 3.1] consisting of the presenting functor $F$ and the opposite of the dense functor which are related via an equivalence between their domain categories and an adjunction between their codomain categories. Given such a setting, [LWMU26a, Theorem 3.2] states that the monad induced by the adjunction can be presented, up to an isomorphism of monads, by a codensity monad of $F$ induced from a pointwise right Kan extension of $F$ along itself.

## 1.2 Our main contribution

We present a strengthening of this result by strictifying it in two ways. First, we will replace the isomorphism of monads by a strict equality, and second, we will construct an explicit pointwise right Kan extension of $F$ that satisfies the requirement. The three arXiv versions of [LWMU26a] contain four proofs of [LWMU26a, Theorem 3.2]. Each of them is rather abstract, verifying the existence of a pointwise right Kan extension while the explicit definition of the Kan extension is obscured by the abstract category-theoretic machinery used to prove the statement. In contrast, our proof is purely constructive, describing concrete formulas for the limits inducing the pointwise Kan extension. We will also present a second entirely constructive proof that directly establishes the desired Kan extension without using the machinery of limits. We give a precise statement of the main result of our paper below, see Theorem 1.2. For this, we need the definition of a codensity environment.

**Definition 1.1.** (Cf. [LWMU26a, Definition 3.1].) A *codensity environment* consists of the following data:

- small categories $\mathcal{X}$ and $\mathcal{Y}$,
- a functor $F\colon \mathcal{X} \to \mathcal{C}$,
- a codense functor $G\colon \mathcal{Y} \to \mathcal{D}$,
- an equivalence of categories $E\colon \mathcal{X} \to \mathcal{C}$,
- an adjunction $(L, R, \eta, \varepsilon)\colon \mathcal{C} \to \mathcal{D}$,
- a natural isomorphism $\chi\colon F \Rightarrow RGE\colon \mathcal{X} \to \mathcal{C}$.

**Theorem 1.2.** *Given a codensity environment as above, the functor $F\colon \mathcal{X} \to \mathcal{C}$ admits a pointwise right Kan extension along itself such that the induced codensity monad $\mathrm{Cody}(F)$ of $F$ coincides with the monad induced by the given adjunction $(L, R, \eta, \varepsilon)$, that is, $\mathrm{Cody}(F) = (RL, R\varepsilon L, \eta)$.*

We will repeat both the definition and the theorem in Section 3.

**Motivation and applications to theoretical computer science.** The data of an explicit pointwise right Kan extension (compared to its mere existence) and the strengthening of the monad isomorphism $(RL, R\varepsilon L, \eta) \cong \mathrm{Cody}(F)$ to a strict equality of monads provides immediate conceptual and pragmatic benefits to various areas of theoretical computer science. Examples include mechanized reasoning and formalization in interactive theorem provers, such as Agda, Coq, and Lean, [XZH+19, AN21], type theory [KSU18, ALV18, TTS18], denotational semantics and computational effects [Jas09, Hin12], as well as coalgebraic automata theory [CAMU16, UACM17, GPR20, ACMU21].

**Structure of the paper.** We will first provide some background knowledge on right Kan extensions and codensity monads used throughout. Afterwards, we will develop our two-sided strengthening of [LWMU26a, Theorem 3.2] and present the two constructive proofs announced above.

# 2 Background on right Kan extensions and codensity monads

We suppose that the reader is familiar with basic category theory and the definition of a monad on a category, see [Rie16], for example.

## 2.1 Right Kan extensions

In this section, we provide some general theory on right Kan extensions used throughout this paper. The contents of this section is based on [Rie16, § 6.1, 6.2] and [LWMU26a, § 2].

**Definition 2.1.** Let $\mathcal{X}$, $\mathcal{A}$ and $\mathcal{C}$ be categories, and let $J\colon \mathcal{X} \to \mathcal{A}$ and $F\colon \mathcal{X} \to \mathcal{C}$ be functors. A *right Kan extension* of $F$ along $J$ is a pair $(\mathrm{Ran}_J F, \gamma)$ consisting of a functor $\mathrm{Ran}_J F\colon \mathcal{A} \to \mathcal{C}$ and a natural transformation $\gamma\colon (\mathrm{Ran}_J F) \circ J \Rightarrow F$ satisfying the following universal property: For every pair $(K, \alpha)$ of a functor $K\colon \mathcal{A} \to \mathcal{C}$ and a natural transformation $\alpha\colon KJ \Rightarrow F$, there exists a unique natural transformation $\phi\colon K \Rightarrow \mathrm{Ran}_J F$ with $\alpha = \gamma \circ \phi J$, as illustrated below.

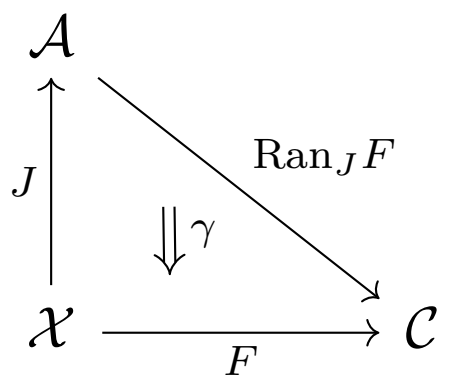

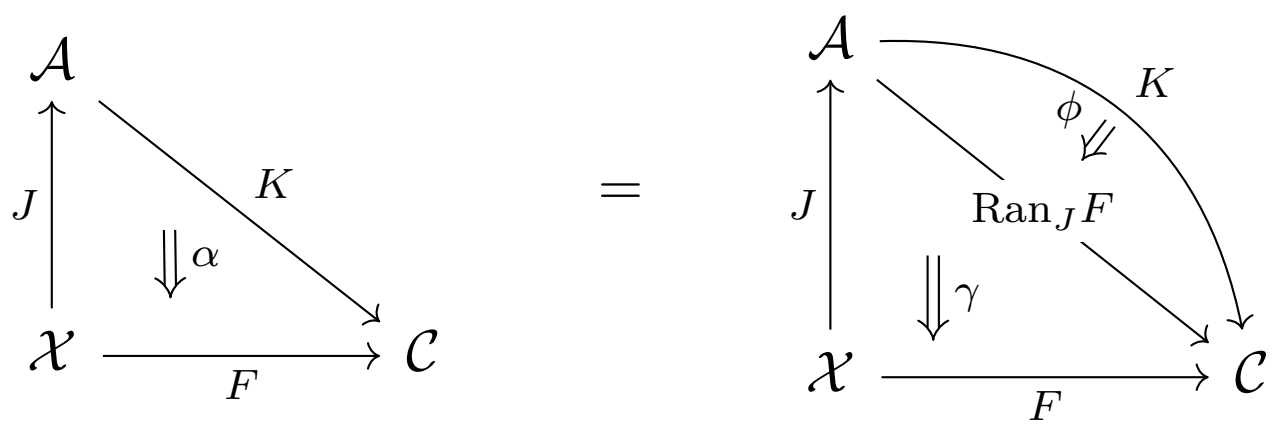

In other words, for every functor $K\colon \mathcal{A} \to \mathcal{C}$, the following map is bijective:

$$\begin{aligned} \mathrm{Nat}_{\mathcal{A},\mathcal{C}}(K, \mathrm{Ran}_J F) &\longrightarrow \mathrm{Nat}_{\mathcal{X},\mathcal{C}}(KJ, F) \\ \phi &\longmapsto \gamma \circ \phi J \end{aligned}$$

where $\mathrm{Nat}_{\mathcal{A},\mathcal{C}}(K, \mathrm{Ran}_J F)$ denotes the class of all natural transformations from $K$ to $\mathrm{Ran}_J F$.

There is a special class of right Kan extensions induced by limits, which we will now introduce.

**Definition 2.2.** Let $\mathcal{X}$ be a small category, let $\mathcal{A}$ be a locally small category, let $J\colon \mathcal{X} \to \mathcal{A}$ be a functor, and let $A$ be an object of $\mathcal{A}$. The *comma category* $A \downarrow J$ is the category whose objects are the pairs $(X, f)$ of an object $X \in \mathrm{Ob}(\mathcal{X})$ and a morphism $f\colon A \to JX$ in $\mathcal{A}$ and whose morphisms $u\colon (X, f) \to (Y, g)$ are the morphisms $u\colon X \to Y$ in $\mathcal{X}$ with $Ju \circ f = g$. The composition and identity morphisms are induced by those of $\mathcal{X}$. Equivalently, the comma category $A \downarrow J$ can be described as the category of elements of the functor $\mathcal{A}(A, J(-))\colon \mathcal{X} \to \mathsf{Set}$.

We denote by $\pi^{A,J}$ the canonical projection functor

$$\pi^{A,J}\colon A \downarrow J \to \mathcal{A}$$

given by $\pi^{J,A}(X, f) \coloneqq X$ and $\pi^{J,A}(u) \coloneqq u$.

**Proposition 2.3.** (Right Kan extension induced by limits). *Let $J\colon \mathcal{X} \to \mathcal{A}$ and $F\colon \mathcal{X} \to \mathcal{C}$ be functors where $\mathcal{X}$ is a small category, $\mathcal{A}$ is a locally small category, and $\mathcal{C}$ is any category. Suppose that for every $A \in \mathrm{Ob}(\mathcal{A})$, the composite functor*

$$\begin{aligned} F \circ \pi^{J,A}\colon A \downarrow J \xrightarrow{\pi^{J,A}} \mathcal{X} \xrightarrow{F} \mathcal{C}, \quad (X, f) &\mapsto FX \\ u &\mapsto Fu \end{aligned}$$

*admits and is endowed with a limit $(\lim(F \circ \pi^{A,J}), \xi^A)$. Then $F$ admits a right Kan extension $(\mathrm{Ran}_J F, \gamma)$ along $J$ given as follows. The functor $\mathrm{Ran}_J F\colon \mathcal{A} \to \mathcal{C}$ sends any object $A \in \mathrm{Ob}(\mathcal{A})$ to the chosen limit object of $F \circ \pi^{J,A}$,*

$$(\mathrm{Ran}_J F)A \coloneqq \lim(F \circ \pi^{J,A}) \quad \in \mathrm{Ob}(\mathcal{C}),$$

*and any morphism $h\colon A \to B$ in $\mathcal{A}$ to the unique morphism in $\mathcal{C}$ of the form*

$$(\mathrm{Ran}_J F)h\colon (Ran_J F)A \to (Ran_J F)B$$

*which renders the following triangle in $\mathcal{C}$ commutative for each $(X, f\colon B \to JX) \in \mathrm{Ob}(B \downarrow J)$:*

$$\begin{array}{ccc} (\mathrm{Ran}_J F)A & & \\ {\scriptstyle (\mathrm{Ran}_J F)h}\big\downarrow & \searrow^{\xi^A_{(X,fh)}} & \\ (\mathrm{Ran}_J)B & \xrightarrow[\xi^B_{(X,f)}]{} & FX. \end{array} \tag{2.4}$$

*The natural transformation $\gamma\colon (\mathrm{Ran}_J F) \circ J \Rightarrow F\colon \mathcal{X} \to \mathcal{C}$ is the family of, for each $X \in \mathrm{Ob}(\mathcal{X})$,* *the leg of* $(\lim(F \circ \pi^{JX,J}), \xi^{JX})$ *at* $(X, \mathrm{id}_{JX}) \in \mathrm{Ob}(JX \downarrow J)$,

$$\gamma_X \coloneqq \xi^{JX}_{(X,\mathrm{id}_{JX})} \colon (\mathrm{Ran}_J F)JX = \lim(F \circ \pi^{JX,J}) \to FX.$$

A proof can be found in [Rie16, § 6.2].

**Definition 2.5.** In the setting of the above proposition, we refer to $(\mathrm{Ran}_J F, \gamma)$ as the *right Kan extension* of $F$ along $J$ *induced* by the collection of limits $(\lim(F \circ \pi^{A,J}), \xi^A)$ for $A \in \mathrm{Ob}(\mathcal{A})$. Right Kan extensions of this form are called *pointwise*.

## 2.2 Codensity monads

Basing on [Lor23, § 2.3] (updated arXiv version of [Lor21]) and [LWMU26a, § 2], we now introduce codensity monads.

**Definition 2.6.** Let $F \colon \mathcal{X} \to \mathcal{C}$ be a functor of categories. Suppose that $F$ admits a right Kan extension along itself $(\mathrm{Ran}_F F, \gamma)$. The *codensity monad* of $F$ (with respect to the given Kan extension) is the monad $\mathrm{Cody}(F) \coloneqq (\mathrm{Ran}_F F, \mu, \eta)$ whose multiplication is the unique natural transformation $\mu \colon (\mathrm{Ran}_F F) \circ (\mathrm{Ran}_F F) \Rightarrow \mathrm{Ran}_F F$ making the square on the left-hand side below commute, and whose monad unit is the unique natural transformation $\eta \colon \mathrm{id}_{\mathcal{C}} \Rightarrow \mathrm{Ran}_F F$ making the triangle on the right-hand side below commute.

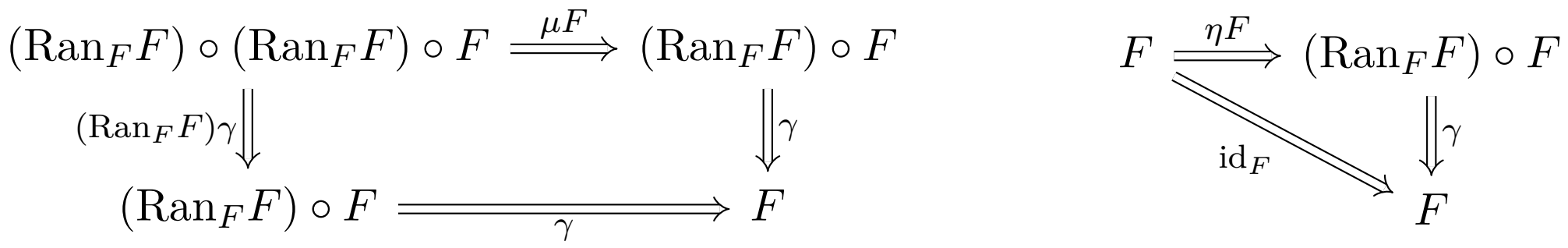

The existence of $\mu$ and $\eta$ follows from the universal property of the right Kan extension $(\mathrm{Ran}_F F, \gamma)$ applied to the composite natural transformation $\gamma \circ (\mathrm{Ran}_F F)\gamma$ and to the identity natural transformation of $F$, respectively. By direct inspection, one shows that the triple $(\mathrm{Ran}_F F, \mu, \eta)$ satisfies the axioms of a monad.

In the case of pointwise right Kan extensions, the monad multiplication and unit of $\mathrm{Cody}(F)$ allow a convenient equivalent characterization, described in the lemma below. The result is stated without proof in [LWMU26a, § 2]. For completeness, we will prove it here.

**Lemma 2.7.** *Let* $\mathcal{X}$ *be a small category and* $\mathcal{C}$ *a locally small category, let* $F \colon \mathcal{X} \to \mathcal{C}$ *be a functor, and suppose that for each* $A \in \mathrm{Ob}(\mathcal{A})$*, the composite functor*

$$\begin{aligned} F \circ \pi^A \colon A \downarrow F \xrightarrow{\pi^A} \mathcal{X} \xrightarrow{F} \mathcal{C}, \quad (X, f) &\mapsto FX \\ u &\mapsto Fu \end{aligned}$$

*admits a limit* $(\lim(F \circ \pi^A), \xi^A)$ *(where we simply write* $\pi^A$ *for* $\pi^{A,F}$*). We denote by* $(\mathrm{Ran}_F F, \gamma)$ *the induced (pointwise) right Kan extension of* $F$ *along itself, see Proposition 2.3, and by* $\mathrm{Cody}(F) = (\mathrm{Ran}_F F, \mu, \eta)$ *the corresponding codensity monad of* $F$*. Then the components of the monad multiplication* $\mu$ *and the monad unit* $\eta$ *at any* $A \in \mathrm{Ob}(\mathcal{C})$ *are the unique morphisms* $\mu_A \colon (\mathrm{Ran}_F F)(\mathrm{Ran}_F F)A \to (\mathrm{Ran}_F F)A$ *and* $\eta_A \colon A \to (\mathrm{Ran}_F F)A$ *in* $\mathcal{C}$ *such that for every*

$(X, f) \in \mathrm{Ob}(A \downarrow F)$*, the following triangles in* $\mathcal{C}$ *commute:*

$$
\begin{tikzcd}
(\mathrm{Ran}_F F)(\mathrm{Ran}_F F)A \arrow[d, "\mu_A"'] \arrow[rd, "\xi^{(\mathrm{Ran}_F F)A}_{(X, \xi^A_{(X,f)})}"] & \\
(\mathrm{Ran}_F F)A \arrow[r, "\xi^A_{(X,f)}"'] & FX
\end{tikzcd}
\qquad
\begin{tikzcd}
A \arrow[d, "\eta_A"'] \arrow[rd, "f"] & \\
(\mathrm{Ran}_F F)A \arrow[r, "\xi^A_{(X,f)}"'] & FX.
\end{tikzcd}
\tag{2.8}
$$

*Proof.* Given $A \in \mathrm{Ob}(\mathcal{C})$, we first show that there exists a unique morphism $\mu_A$ as described in the lemma. For any $(X, f) \in \mathrm{Ob}(A \downarrow F)$, the component of $\xi^A$ at $(X, f)$ is a morphism in $\mathcal{C}$ of the form $\xi^A_{(X,f)} \colon (\mathrm{Ran}_F F)A \to FX$, so $(X, \xi^A_{(X,f)})$ is an object of the comma category $(\mathrm{Ran}_F F)A \downarrow F$. We consider the component of $\xi^{(\mathrm{Ran}_F F)A}$ at $(X, \xi^A_{(X,f)})$:

$$
\xi^{(\mathrm{Ran}_F F)A}_{(X, \xi^A_{(X,f)})} \colon (\mathrm{Ran}_F F)(\mathrm{Ran}_F F)A \to FX.
$$

These morphisms exhibit the object $(\mathrm{Ran}_F F)(\mathrm{Ran}_F F)A$ as a cone over $F \circ \pi^A$. Indeed, given any morphism $u \colon (X, f) \to (Y, g)$ in $A \downarrow F$, since $(\mathrm{Ran}_F F)A, \xi^A)$ is a cone over $F \circ \pi^A$, we have $Fu \circ \xi^A_{(X,f)} = \xi^A_{(Y,g)}$, so $u$ is a morphism in $(\mathrm{Ran}_F F)A \downarrow F$ from $(X, \xi^A_{(X,f)})$ to $(Y, \xi^A_{(Y,g)})$. Therefore, again since $(\mathrm{Ran}_F F)A, \xi^A)$ is a cone over $F \circ \pi^A$, the triangle below commutes:

$$
\begin{tikzcd}
& (\mathrm{Ran}_F F)(\mathrm{Ran}_F F)A \arrow[ld, "\xi^{(\mathrm{Ran}_F F)A}_{(X, \xi^A_{(X,f)})}"'] \arrow[rd, "\xi^{(\mathrm{Ran}_F F)A}_{(X, \xi^A_{(Y,g)})}"] & \\
FX \arrow[rr, "Fu"'] & & FY.
\end{tikzcd}
$$

By the universal property of $(\mathrm{Ran}_F F)A, \xi^A)$ as a limit of $F \circ \pi^A$, there exists a unique morphism $\widetilde{\mu}_A \colon (\mathrm{Ran}_F F)(\mathrm{Ran}_F F)A \to (\mathrm{Ran}_F F)A$ rendering the left-hand triangle of (2.8) commutative (for $\widetilde{\mu}_A$ in place of $\mu_A$). By construction of the unit multiplication $\mu$, to show that the family $\widetilde{\mu} := (\widetilde{\mu}_A)_{A \in \mathrm{Ob}(\mathcal{C})}$ and $\mu$ coincide, it suffices to verify that $\widetilde{\mu}$ is a natural transformation and makes the square

$$
\begin{tikzcd}
(\mathrm{Ran}_F F) \circ (\mathrm{Ran}_F F) \circ F \arrow[r, Rightarrow, "\widetilde{\mu}F"] \arrow[d, Rightarrow, "(\mathrm{Ran}_F F)\gamma"'] & (\mathrm{Ran}_F F) \circ F \arrow[d, Rightarrow, "\gamma"] \\
(\mathrm{Ran}_F F) \circ F \arrow[r, Rightarrow, "\gamma"'] & F
\end{tikzcd}
\tag{2.9}
$$

commute. To prove naturality, let $h \colon A \to B$ be any morphism in $\mathcal{C}$, and consider the square

$$
\begin{tikzcd}
(\mathrm{Ran}_F F)(\mathrm{Ran}_F F)A \arrow[r, "(\mathrm{Ran}_F F)(\mathrm{Ran}_F F)h"] \arrow[d, "\widetilde{\mu}_A"'] & (\mathrm{Ran}_F F)(\mathrm{Ran}_F F)B \arrow[d, "\widetilde{\mu}_B"] \\
(\mathrm{Ran}_F F)A \arrow[r, "(\mathrm{Ran}_F F)h"'] & (\mathrm{Ran}_F F)B.
\end{tikzcd}
$$

By the universal property of the limit $((\mathrm{Ran}_F F)B, \xi^B)$ of $F \circ \pi^B$, to prove commutativity of the square, it suffices to show that for any $(X, f) \in \mathrm{Ob}(B \downarrow F)$, the post-compositions with $\xi^B_{(X,f)}$ agree. We compute:

$$
((\mathrm{Ran}_F F)(\mathrm{Ran}_F F)A \xrightarrow{\widetilde{\mu}_A} (\mathrm{Ran}_F F)A \xrightarrow{(\mathrm{Ran}_F F)h} (\mathrm{Ran}_F F)B \xrightarrow{\xi_{(X,f)^B}} FX)
$$

$$
\begin{aligned}
&= ((\mathrm{Ran}_F F)(\mathrm{Ran}_F F)A \xrightarrow{\widetilde{\mu}_A} (\mathrm{Ran}_F F)A \xrightarrow{\xi^{A}_{(X,fh)}} FX) \\
&= ((\mathrm{Ran}_F F)(\mathrm{Ran}_F F)A \xrightarrow{\xi^{(\mathrm{Ran}_F F)A}_{(X,\xi^{A}_{(X,fh)})}} FX)
\end{aligned}
$$

and

$$
\begin{aligned}
&((\mathrm{Ran}_F F)(\mathrm{Ran}_F F)A \xrightarrow{(\mathrm{Ran}_F F)(\mathrm{Ran}_F F)h} (\mathrm{Ran}_F F)(\mathrm{Ran}_F F)B \xrightarrow{\widetilde{\mu}_B} (\mathrm{Ran}_F F)B \xrightarrow{\xi_{(X,f)^B}} FX) \\
&= ((\mathrm{Ran}_F F)(\mathrm{Ran}_F F)A \xrightarrow{(\mathrm{Ran}_F F)(\mathrm{Ran}_F F)h} (\mathrm{Ran}_F F)(\mathrm{Ran}_F F)B \xrightarrow{\xi^{(\mathrm{Ran}_F F)B}_{(X,\xi^{B}_{(X,f)})}} FX) \\
&= ((\mathrm{Ran}_F F)(\mathrm{Ran}_F F)A \xrightarrow{\xi^{(\mathrm{Ran}_F F)A}_{(X,\xi^{B}_{(X,f)} \circ (\mathrm{Ran}_F F)h)}} FX) \\
&= ((\mathrm{Ran}_F F)(\mathrm{Ran}_F F)A \xrightarrow{\xi^{(\mathrm{Ran}_F F)A}_{(X,\xi^{A}_{(X,fh)})}} FX),
\end{aligned}
$$

where the last equality follows from the construction of the morphism $(\mathrm{Ran}_F F)h$. This proves naturality of $\widetilde{\mu}$. We now verify commutativity of the square (2.9) at each object $X \in \mathrm{Ob}(\mathcal{C})$. We have:

$$
\begin{aligned}
&((\mathrm{Ran}_F F)(\mathrm{Ran}_F F)FX \xrightarrow{(\mathrm{Ran}_F F)\gamma_X} (\mathrm{Ran}_F F)FX \xrightarrow{\gamma_X} FX) \\
&= ((\mathrm{Ran}_F F)(\mathrm{Ran}_F F)FX \xrightarrow{(\mathrm{Ran}_F F)\xi^{FX}_{(X,\mathrm{id}_{FX})}} (\mathrm{Ran}_F F)FX \xrightarrow{\xi^{FX}_{(X,\mathrm{id}_{FX})}} FX) \\
&= ((\mathrm{Ran}_F F)(\mathrm{Ran}_F F)FX \xrightarrow{\xi^{(\mathrm{Ran}_F F)FX}_{(X,\xi_{(X,\mathrm{id}_{FX})})}} FX) \\
&= ((\mathrm{Ran}_F F)(\mathrm{Ran}_F F)FX \xrightarrow{\widetilde{\mu}_{FX}} (\mathrm{Ran}_F F)FX \xrightarrow{\gamma_X} FX).
\end{aligned}
$$

Hence, $\widetilde{\mu}$ and $\mu$ coincide.

To prove the statement about $\eta$, one can proceed in the same way. $\square$

**Definition 2.10.** (Cf. [LWMU26a, § 2]). Let $F\colon \mathcal{X} \to \mathcal{C}$ be a functor from a small category $\mathcal{X}$ to a locally small category $\mathcal{C}$. Given $A \in \mathrm{Ob}(\mathcal{C})$, then by definition of $A \downarrow F$, the object $A$ together with the family $(f)_{(X,f)\in\mathrm{Ob}(A\downarrow F)}$ is a cone over $F \circ \pi^A\colon A \downarrow F \to \mathcal{C}$. We say that the functor $F\colon \mathcal{X} \to \mathcal{C}$ is *codense* iff for every $A \in \mathrm{Ob}(\mathcal{C})$, this cone is a limit of $F \circ \pi^A$.

**Remark 2.11.** If the functor $F$ is codense, then by Proposition 2.3, the collection of limits $(A, (f)_{(X,f)\in\mathrm{Ob}(A\downarrow F)})$ of $F \circ \pi^A$ for $A \in \mathrm{Ob}(\mathcal{C})$ induces a (pointwise) right Kan extension of $F$ along itself. One can easily show that this Kan extension is given by the identity functor $\mathrm{id}_{\mathcal{C}}$ and the identity natural transformation $\mathrm{id}_F\colon \mathrm{id}_{\mathcal{C}} \circ F \Rightarrow F$. The corresponding codensity monad of $F$ is the trivial monad on $\mathcal{C}$, meaning $(\mathrm{id}_{\mathcal{C}}, \mathrm{id}_{\mathrm{id}_{\mathcal{C}}}, \mathrm{id}_{\mathrm{id}_{\mathcal{C}}})$. Conversely, one can show that if $F$ admits a pointwise right Kan extension along itself such that the associated codensity monad of $F$ is trivial, then $F$ is codense.

**Remark 2.12.** Let $(L, R, \eta, \varepsilon)$ be an adjunction between categories $\mathcal{C}$ and $\mathcal{D}$. It induces a monad on $\mathcal{C}$ consisting of

- the composite functor $RL\colon \mathcal{C} \to \mathcal{C}$,

- the whiskered natural transformation $\mu \coloneqq R\varepsilon L \colon RLRL \Rightarrow RL$,
- the unit $\eta \colon \mathrm{id}_{\mathcal{C}} \Rightarrow RL$.

(See, for example, [Rie16, Lemma 5.1.3].)

**Proposition 2.13.** *In the above setting, the monad $(RL, R\varepsilon L, \eta)$ is a codensity monad of the right adjoint $R \colon \mathcal{D} \to \mathcal{C}$, that is, there exists a right Kan extension of $R$ along itself such that the associated codensity monad of $R$ is $(RL, R\varepsilon L, \eta)$.*

This proposition is a strictification of [Lei13, Proposition 6.1], which states that $R$ admits a codensity monad *isomorphic* to $(RL, R\varepsilon L, \eta)$. The proof in [Lei13] is done by abstract isomorphisms of ends, obscuring the explicit structure of the codensity monad. We will present a constructive proof, providing an explicit right Kan extension of $R$ which induces the desired monad and thus proving the stronger statement in our version of the proposition. We will use the strictified result in Example 2.17.

*Proof of Proposition 2.13.* We show that the endofunctor $R \colon \mathcal{C} \to \mathcal{C}$ together with the whiskered natural transformation $\gamma \coloneqq R\varepsilon \colon RLR \Rightarrow R$ is a right Kan extension of $R$ along itself, that is, that for any functor $K \colon \mathcal{C} \to \mathcal{C}$, the following map is bijective:

$$
\begin{aligned}
\mathrm{Nat}_{\mathcal{C},\mathcal{C}}(K, RL) &\longrightarrow \mathrm{Nat}_{\mathcal{X},\mathcal{C}}(KR, R) \\
\phi &\longmapsto \gamma \circ \phi R.
\end{aligned}
\tag{2.14}
$$

Given a natural transformation $\alpha \colon KR \Rightarrow R \colon \mathcal{D} \to \mathcal{C}$, we define $\phi$ to be the composite natural transformation

$$
\phi \colon K \xRightarrow{K\eta} KRL \xRightarrow{\alpha L} RL.
$$

It satisfies $\gamma \circ \phi R = \alpha$ because

$$
\begin{aligned}
\gamma \circ \phi R &= R\varepsilon \circ \alpha LR \circ K\eta R \\
&= \alpha \circ KR\varepsilon \circ K\eta R && \text{(naturality of } \alpha) \\
&= \alpha. && \text{(right zigzag identity for } (L, R, \eta, \varepsilon))
\end{aligned}
$$

To verify uniqueness of $\phi$, let $\psi \colon K \Rightarrow RL$ be any natural transformation satisfying $\gamma \circ \psi R = \alpha$. Then

$$
\begin{aligned}
\phi &= \alpha L \circ K\eta = R\varepsilon L \circ \psi RL \circ K\eta \\
&= R\varepsilon L \circ RL\eta \circ \psi && \text{(naturality of } \psi) \\
&= \psi. && \text{(left zigzag identity for } (L, R, \eta, \varepsilon))
\end{aligned}
$$

This proves bijectivity of the map (2.14), so $(RL, \gamma = R\varepsilon)$ is a right Kan extension of $R$ along itself.

It remains to show that the corresponding codensity monad of $R$, name it $\mathrm{Cody}(R) = (RL, \mu^{\mathrm{C}}, \eta^{\mathrm{C}})$, coincides with the monad $(RL, R\varepsilon L, \eta)$. By construction, $\mu^{\mathrm{C}}$ is the unique natural transformation $\mu^{\mathrm{C}} \colon RLRL \Rightarrow RL$ which renders the following square commutative:

$$
\begin{array}{ccc}
RLRLR & \overset{\mu^{\mathrm{C}}R}{\Longrightarrow} & RLR \\
{\scriptstyle RL\gamma}\big\Downarrow & & \big\Downarrow{\scriptstyle \gamma} \\
RLR & \underset{\gamma}{\Longrightarrow} & R.
\end{array}
$$

Naturality of $\varepsilon \colon LR \Rightarrow \mathrm{id}_{\mathcal{D}}$ implies that

$$\gamma \circ R\varepsilon LR = R\varepsilon \circ R\varepsilon LR = R\varepsilon \circ RLR\varepsilon = \gamma \circ RL\gamma,$$

which implies that $\mu^{\mathrm{C}}$ is equal to $R\varepsilon L$. Similarly, $\eta^{\mathrm{C}}$ was constructed as the unique natural transformation $\mathrm{id}_{\mathcal{C}} \Rightarrow RL$ for which the following triangle commutes:

$$
\begin{array}{ccc}
R & \overset{\eta^{\mathrm{C}}}{\Longrightarrow} & RLR \\
 & {\scriptstyle \mathrm{id}_R}\searrow & \big\Downarrow{\scriptstyle \gamma} \\
 & & R.
\end{array}
$$

By the right zigzag identity for $(L, R, \eta, \varepsilon)$, we have $\gamma \circ \eta R = R\varepsilon \circ \eta R = \mathrm{id}_R$, so $\eta^{\mathrm{C}}$ agrees with $\eta$. We deduce that the monads $\mathrm{Cody}(R) = (RL, \mu^{\mathrm{C}}, \eta^{\mathrm{C}})$ and $(RL, R\varepsilon L, \eta)$ coincide. $\square$

**Definition 2.15.** (Cf. [LWMU26a, § 2].) A *codensity presentation* of a monad $(T, \mu, \eta)$ on a category $\mathcal{C}$ is a quadruple $(\mathcal{X}, F, \mathrm{Ran}_F F, \gamma)$ where

- $\mathcal{X}$ is a category,
- $F \colon \mathcal{X} \to \mathcal{C}$ is a functor,
- $(\mathrm{Ran}_F F, \gamma)$ is a right Kan extension of $F$ along itself

such that $(T, \mu, \eta)$ is isomorphic to the associated codensity monad $\mathrm{Cody}(F)$ of $F$ in the category of monads on $\mathcal{C}$ and monad morphisms over $\mathrm{id}_{\mathcal{C}}$. Concretely, this means that there exists a natural isomorphism of functors $\varphi \colon T \Rightarrow \mathrm{Ran}_F F$ making the following two diagrams commute:

$$
\begin{array}{ccc}
T \circ T & \overset{\mu}{\Longrightarrow} & T \\
{\scriptstyle \varphi * \varphi}\big\Downarrow & & \big\Downarrow{\scriptstyle \varphi} \\
(\mathrm{Ran}_F F) \circ (\mathrm{Ran}_F F) & \underset{\mu^{\mathrm{C}}}{\Longrightarrow} & \mathrm{Ran}_F F
\end{array}
\qquad \text{and} \qquad
\begin{array}{ccc}
 & \mathrm{id}_{\mathcal{C}} & \\
{\scriptstyle \eta}\swarrow & & \searrow{\scriptstyle \eta^{\mathrm{C}}} \\
T & \underset{\varphi}{\Longrightarrow} & \mathrm{Ran}_F F.
\end{array}
$$

We say that the codensity presentation $(\mathcal{X}, F, \mathrm{Ran}_F F, \gamma)$ is *strict* iff the monad $(T, \mu, \eta)$ is equal (not only isomorphic) to the codensity monad $\mathrm{Cody}(F)$ of $F$.

**Example 2.16.** For every functor $F \colon \mathcal{X} \to \mathcal{C}$ with a right Kan extension $(\mathrm{Ran}_F F, \gamma)$ along itself, the tuple $(\mathcal{X}, F, \mathrm{Ran}_F F, \gamma)$ is a strict codensity presentation of the codensity monad of $F$ induced by $(\mathrm{Ran}_F F, \gamma)$.

**Example 2.17.** Let $(L, R, \eta, \varepsilon) \colon \mathcal{C} \to \mathcal{D}$ be an adjunction. By Proposition 2.13, $RL \colon \mathcal{C} \to \mathcal{C}$ and $R\varepsilon \colon RLR \Rightarrow R$ form a right Kan extension of $R$ along itself whose associated codensity monad $\mathrm{Cody}(R)$ agrees with the monad $(RL, R\varepsilon L, \eta)$ induced by the given adjunction. Thus, the monad $(RL, R\varepsilon L, \eta)$ admits a strict codensity presentation given by $(\mathcal{D}, R, RL, R\varepsilon)$.

Note that every monad $(T, \mu, \eta)$ on a category $\mathcal{C}$ can be obtained from an adjunction, such as the Kleisli and Eilenberg-Moore adjunctions, for example. (See [Rie16, Lemmas 5.2.12 and 5.2.9, respectively].) In particular, every monad admits a strict codensity presentation, or in other words, every monad is a codensity monad.

# 3 Strict codensity presentations via explicit pointwise right Kan extensions

We will now state and prove our main theorem. For this purpose, we need to introduce the notion of a codensity environment.

**Definition 3.1.** (Cf. [LWMU26a, Definition 3.1].) A *codensity environment* consists of the following data:

- small categories $\mathcal{X}$ and $\mathcal{Y}$,
- locally small categories $\mathcal{C}$ and $\mathcal{D}$,
- a functor $F\colon \mathcal{X} \to \mathcal{C}$,
- a codense functor $G\colon \mathcal{Y} \to \mathcal{D}$,
- an equivalence of categories $E\colon \mathcal{X} \to \mathcal{Y}$,
- an adjunction $(L, R, \eta, \varepsilon)\colon \mathcal{C} \to \mathcal{D}$,
- a natural isomorphism $\chi\colon F \Rightarrow RGE\colon \mathcal{X} \to \mathcal{C}$.

In diagrammatic terms, this can be illustrated as shown below, leaving $\eta$, $\varepsilon$, and $\chi$ implicit.

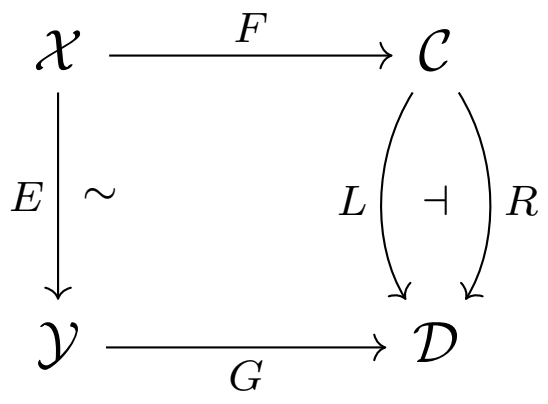

Note that the existence of $\chi$ means that the outer square commutes up to natural isomorphism.

**Remark 3.2.** The above definition of a codensity environment closely follows the definition of a codensity setting in [LWMU26a, Definition 3.1]. However, to simplify the notations in the proof of our main theorem stated below, we have decided to replace the opposite of the dense functor $G\colon \mathcal{D}_0 \to \mathcal{D}$ in [LWMU26a, Definition 3.1] by a codense functor $G\colon \mathcal{Y} \to \mathcal{D}$. (A functor is *dense* iff its opposite functor is codense.) Doing so, we avoid working with opposite categories and dual adjunctions. To avoid confusion with the definition in [LWMU26a], we refer to the above concept as a *codensity environment* rather than adopting the name *codensity setting*.

**Theorem 3.3.** *Suppose we are given a codensity environment as in Definition 3.1. Then the functor $F\colon \mathcal{X} \to \mathcal{C}$ admits a pointwise right Kan extension along itself such that the induced codensity monad $\mathrm{Cody}(F)$ of $F$ coincides with the monad induced by the given adjunction*

*$(L, R\eta, \varepsilon)$, that is, $\mathrm{Cody}(F) = (RL, R\varepsilon L, \eta)$. Equivalently speaking, the monad $(RL, R\varepsilon L, \eta)$ on $\mathcal{C}$ induced by the adjunction admits a strict codensity presentation given by $(\mathcal{X}, F, \mathrm{Ran}_F F, \gamma)$ for some pointwise right Kan extension $(\mathrm{Ran}_F F, \gamma)$ of $F$ along itself (where necessarily, we have $\mathrm{Ran}_F F = RL$).*

**Remark 3.4.** As mentioned in the introduction, the above theorem is a two-fold strictification of [LWMU26a, Theorem 3.2]. While this latter theorem only provides an ordinary codensity presentation for the monad $(RL, R\varepsilon L, \eta)$, our theorem generates a strict codensity presentation, in that we obtain a strict equality of monads $\mathrm{Cody}(F) = (RL, R\varepsilon L, \eta)$ rather than a mere isomorphism. Furthermore, we will present two constructive proofs of the result, giving rise to a specific pointwise right Kan extension of $F$ along itself which satisfies the required condition.

I could not find any constructive proof in the literature. In [LWMU26a], the authors give a proof sketch of [LWMU26a, Theorem 3.2] using abstract computations of limits. The proof sketch is completed in the arXiv versions of the paper and was first published in [LWMU26b, version 1, Appendix A.1]. In total, the arXiv preprints contain four different proofs of the theorem: In addition to the proof via abstract computations of limits, the authors present a proof via abstract computations exploiting properties of right Kan extensions in [LWMU26b, version 1, Appendix A.2], an abstract proof based on pushforward monads in [LWMU26b, version 2, Appendix A.2], and a proof via string diagrams in [LWMU26b, versions 1 and 2, Appendix A.3]. However, each of these four proofs merely shows existence of the pointwise right Kan extension. In contrast, both of our proofs will be entirely constructive producing an explicit formula for the desired Kan extension: In the first proof, this will be derived from concretely described limits, while the second proof provides an explicit right Kan extension in a direct way without using the category-theoretic machinery of limits.

*Proof of Theorem 3.3.* We have to endow the endofunctor $RL\colon \mathcal{C} \to \mathcal{C}$ with the structure of a pointwise right Kan extension of $F$ along itself. Given an object $A \in \mathrm{Ob}(\mathcal{C})$, we thus need to construct a limit of the functor $F \circ \pi^A\colon A \downarrow F \xrightarrow{\pi^A} \mathcal{X} \xrightarrow{F} \mathcal{C}$. For this, let $(X, f) \in \mathrm{Ob}(A \downarrow F)$. We define $\xi^A_{(X,f)} \in \mathcal{C}(RLA, FX)$ to be the image of $f \in \mathcal{C}(A, FX)$ under the following composite map of sets:

$$\mathcal{C}(A, FX) \xrightarrow{\chi_X \circ (-)} \mathcal{C}(A, RGEX) \xrightarrow{(-)^\flat} \mathcal{D}(LA, GEX) \xrightarrow{R} \mathcal{C}(RLA, RGEX) \xrightarrow{\chi_X^{-1} \circ (-)} \mathcal{C}(RLA, FX)$$

where the second map $(-)^\flat$ sends every morphism $h\colon A \to RGEX$ in $\mathcal{C}$ to its left-adjunct $h^\flat := \varepsilon_{GEX} \circ Lh\colon LA \to GEX$ in $\mathcal{D}$. Thus, $\xi^A_{(X,f)}$ is the following morphism in $\mathcal{C}$:

$$\begin{aligned}
\xi^A_{(X,f)} &:= \chi_X^{-1} \circ R(\varepsilon_{GEX} \circ L(\chi_X \circ f)) \\
&= (RLA \xrightarrow{RLf} RLFX \xrightarrow{RL\chi_X} RLRGEX \xrightarrow{R\varepsilon_{GEX}} RGEX \xrightarrow{\chi_X^{-1}} FX).
\end{aligned}$$

To show that the family $\xi^A$ of these morphisms exhibits $RLA \in \mathrm{Ob}(\mathcal{C})$ as a cone over $F \circ \pi^A$, we have to verify commutativity of the following triangle in $\mathcal{C}$ for each morphism

$u\colon (X, f) \to (Y, g)$ in $A \downarrow F$:

$$
\begin{tikzcd}
& RLA \arrow[dl, "\xi^A_{(X,f)}"'] \arrow[dr, "\xi^A_{(Y,g)}"] & \\
FX \arrow[rr, "Fu"'] & & FY.
\end{tikzcd}
$$

We compute:

$$
\begin{aligned}
&(RLA \xrightarrow{\xi^A_{(X,f)}} FX \xrightarrow{Fu} FY) \\
&= (RLA \xrightarrow{RLf} RLFX \xrightarrow{RL\chi_X} RLRGEX \xrightarrow{R\varepsilon_{GEX}} RGEX \xrightarrow{\chi_X^{-1}} FX \xrightarrow{Fu} FY) \\
&= (RLA \xrightarrow{RLf} RLFX \xrightarrow{RLFu} RLFY \xrightarrow{RL\chi_Y} RLRGEY \xrightarrow{R\varepsilon_{GEY}} RGEY \xrightarrow{\chi_Y^{-1}} FY) \\
&\text{(naturality of } \chi \text{ and } \varepsilon) \\
&= (RLA \xrightarrow{RLg} RLFY \xrightarrow{RL\chi_Y} RLRGEY \xrightarrow{R\varepsilon_{GEY}} RGEY \xrightarrow{\chi_Y^{-1}} FY) \\
&(Fu \circ f = g \text{ since } u \in (A \downarrow F)((X, f), (Y, g))) \\
&= (RLA \xrightarrow{\xi^A_{(Y,g)}} FY).
\end{aligned}
$$

Thus, the pair $(RLA, \xi^A)$ is a cone over $F \circ \pi^A$. We want to prove that it satisfies the universal property of a limit of $F \circ \pi^A$, that is, that for each $B \in \mathrm{Ob}(\mathcal{C})$, the following map is bijective:

$$
\begin{aligned}
\mathcal{C}(B, RLA) &\longrightarrow \mathrm{Nat}_{A \downarrow F, \mathcal{C}}(\mathrm{const}(B), F \circ \pi^A) \\
u &\longmapsto (\xi^A_{(X,f)} \circ u)_{(X,f) \in \mathrm{Ob}(A \downarrow F)}.
\end{aligned}
$$

The adjunction $(L, R, \eta, \varepsilon)\colon \mathcal{C} \to \mathcal{D}$ provides a bijection $\mathcal{C}(B, RLA) \to \mathcal{D}(LB, LA)$, sending $u$ to $\varepsilon_{LA} \circ u$. By assumption, the functor $G\colon \mathcal{Y} \to \mathcal{D}$ is codense, so the object $LA \in \mathrm{Ob}(\mathcal{D})$ together with the family $(k)_{(Y,k) \in \mathrm{Ob}(LA \downarrow G)}$ is a limit of $G \circ \pi^A\colon LA \downarrow G \xrightarrow{\pi^{LA}} \mathcal{Y} \xrightarrow{G} \mathcal{D}$ (where $\pi^{LA}$ means $\pi^{LA,G}$ in contrast to $\pi^A = \pi^{A,F}$). Hence, the following map is bijective:

$$
\begin{aligned}
\mathcal{D}(LB, LA) &\longrightarrow \mathrm{Nat}_{LA \downarrow G, \mathcal{D}}(\mathrm{const}(LB), G \circ \pi^{LA}) \\
v &\longmapsto (k \circ v)_{(Y,k) \in \mathrm{Ob}(LA \downarrow G)}.
\end{aligned}
$$

The idea is to construct a bijective map $\Omega$ fitting into a commutative square as depicted below.

$$
\begin{tikzcd}
\mathcal{C}(B, RLA) \arrow[rrr] \arrow[ddd, "1:1"'] & & & \mathrm{Nat}_{A \downarrow F, \mathcal{C}}(\mathrm{const}(B), F \circ \pi^A) \arrow[ddd, dashed, "\Omega"] \\
& u \arrow[r, mapsto] \arrow[d, mapsto] & (\xi^A_{(X,f)} \circ u)_{(X,f) \in \mathrm{Ob}(A \downarrow F)} & \\
& \varepsilon_{LA} \circ Lu & & \\
\mathcal{D}(LB, LA) \arrow[rrr, "1:1"'] & & & \mathrm{Nat}_{LA \downarrow G, \mathcal{D}}(\mathrm{const}(LB), G \circ \pi^{LA}) \\
& v \arrow[r, mapsto] & (k \circ v)_{(Y,k) \in \mathrm{Ob}(LA \downarrow G)} &
\end{tikzcd}
\tag{3.5}
$$

By assumption, the functor $E\colon \mathcal{Y} \to \mathcal{D}$ is an equivalence of categories, so we may choose a quasi-inverse $E'\colon \mathcal{D} \to \mathcal{Y}$ together with natural isomorphisms $\vartheta\colon \mathrm{id}_{\mathcal{X}} \Rightarrow E'E$ and $\omega\colon EE' \Rightarrow \mathrm{id}_{\mathcal{Y}}$. Let $\alpha\colon \mathrm{const}(B) \Rightarrow F \circ \pi^A\colon A \downarrow F \to \mathcal{C}$ be any natural transformation. Given $(Y, k) \in \mathrm{Ob}(LA \downarrow G)$, we have to define a morphism $\Omega(\alpha)_{(Y,k)} \in \mathcal{D}(LB, GY)$. Denote by $\widetilde{k} \in \mathcal{C}(A, FE'Y)$ the image of $k \in \mathcal{D}(LA, GY)$ under the following composite of bijections:

$$\mathcal{D}(LA, GY) \xrightarrow{(-)^\sharp} \mathcal{C}(A, RGY) \xrightarrow{RG\omega_Y^{-1} \circ (-)} \mathcal{C}(A, RGEE'Y) \xrightarrow{\chi_{E'Y}^{-1} \circ (-)} \mathcal{C}(A, FE'Y)$$

where the first map $(-)^\sharp$ sends every morphism $h\colon LA \to GY$ in $\mathcal{D}$ to its right-adjunct $h^\sharp := Rh \circ \eta_A\colon A \to RGY$ in $\mathcal{C}$. Thus, $\widetilde{k}$ is the following morphism in $\mathcal{C}$:

$$\begin{aligned}
\widetilde{k} &:= \chi_{E'Y}^{-1} \circ RG\omega_Y^{-1} \circ Rk \circ \eta_A \\
&= (A \xrightarrow{\eta_A} RLA \xrightarrow{Rk} RGY \xrightarrow{RG\omega_Y^{-1}} RGEE'Y \xrightarrow{\chi_{E'Y}^{-1}} FE'Y).
\end{aligned}$$

The pair $(E'Y, \widetilde{k})$ is an object of $A \downarrow F$, so we have a well-defined morphism $\alpha_{(E'Y,\widetilde{k})}\colon B \to FE'Y$ in $\mathcal{C}$. We now define $\Omega(\alpha)_{(Y,k)}$ to be the following composite morphism in $\mathcal{D}$:

$$\Omega(\alpha)_{(Y,k)}\colon \quad LB \xrightarrow{L\alpha_{(E'Y,\widetilde{k})}} LFE'Y \xrightarrow{L\chi_{E'Y}} LRGEE'Y \xrightarrow{LRG\omega_Y} LRGY \xrightarrow{\varepsilon_{GY}} GY.$$

This is the left-adjunct of $B \xrightarrow{\alpha_{(E'Y,\widetilde{k})}} FE'Y \xrightarrow{\chi_{E'Y}} RGEE'Y \xrightarrow{RG\omega_Y} RGY$ in $\mathcal{C}$. We want to show that the family $\Omega(\alpha)$ of these morphisms $\Omega(\alpha)_{(Y,k)}$ with $(Y, k) \in \mathrm{Ob}(LA \downarrow G)$ is a natural transformation $\Omega(\alpha)\colon \mathrm{const}(LB) \Rightarrow G \circ \pi^{LA}\colon LA \downarrow G \to \mathcal{D}$, that is, that for every morphism $v\colon (Y_1, k_1) \to (Y_2, k_2)$ in $LA \downarrow G$, the following triangle in $\mathcal{D}$ commutes:

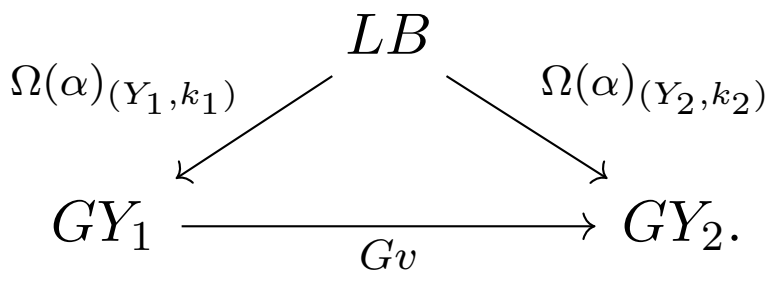

We compute:

$$\begin{aligned}
&(LB \xrightarrow{\Omega(\alpha)_{(Y_1,k_1)}} GY_1 \xrightarrow{Gv} GY_2) \\
&= (LB \xrightarrow{L\alpha_{(E'Y_1,\widetilde{k}_1)}} LFE'Y_1 \xrightarrow{L\chi_{E'Y_1}} LRGEE'Y_1 \xrightarrow{LRG\omega_{Y_1}} LRGY_1 \xrightarrow{\varepsilon_{GY_1}} GY_1 \xrightarrow{Gv} GY_2) \\
&= (LB \xrightarrow{L\alpha_{(E'Y_1,\widetilde{k}_1)}} LFE'Y_1 \xrightarrow{LFE'v} LFE'Y_2 \xrightarrow{L\chi_{E'Y_2}} LRGEE'Y_2 \xrightarrow{LRG\omega_{Y_2}} LRGY_2 \xrightarrow{\varepsilon_{GY_2}} GY_2) \\
&\text{(naturality of } \varepsilon,\ \omega \text{ and } \chi) \\
&= (LB \xrightarrow{L\alpha_{(E'Y_2,\widetilde{k}_2)}} LFE'Y_2 \xrightarrow{L\chi_{E'Y_2}} LRGEE'Y_2 \xrightarrow{LRG\omega_{Y_2}} LRGY_2 \xrightarrow{\varepsilon_{GY_2}} GY_2) \\
&\text{(naturality of } \alpha) \\
&= (LB \xrightarrow{\Omega(\alpha)_{(Y_2,k_2)}} GY_2)
\end{aligned}$$

where the penultimate equality exploits the fact that $E'v$ is a morphism in $A \downarrow F$ of the form

$E'v\colon (E'Y_1, \widetilde{k}_1) \to (E'Y_2, \widetilde{k}_2)$, that is, the triangle in $\mathcal{C}$ illustrated below is commutative.

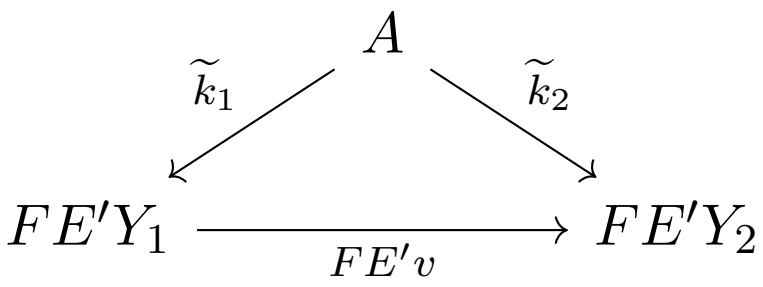

Indeed, we have:

$$
\begin{aligned}
&(A \xrightarrow{\widetilde{k}_1} FE'Y_1 \xrightarrow{FE'v} FE'Y_2) \\
&= (A \xrightarrow{\eta_A} RLA \xrightarrow{Rk_1} RGY_1 \xrightarrow{RG\omega_{Y_1}^{-1}} RGEE'Y_1 \xrightarrow{\chi_{E'Y_1}^{-1}} FE'Y_1 \xrightarrow{FE'v} FE'Y_2) \\
&= (A \xrightarrow{\eta_A} RLA \xrightarrow{Rk_1} RGY_1 \xrightarrow{RGv} RGY_2 \xrightarrow{RG\omega_{Y_2}^{-1}} RGEE'Y_2 \xrightarrow{\chi_{E'Y_2}^{-1}} FE'Y_2) \\
&\text{(naturality of } \chi \text{ and } \omega) \\
&= (A \xrightarrow{\eta_A} RLA \xrightarrow{Rk_2} RGY_2 \xrightarrow{RG\omega_{Y_2}^{-1}} RGEE'Y_2 \xrightarrow{\chi_{E'Y_2}^{-1}} FE'Y_2) \\
&(v \in (LA \downarrow G)((Y_1, k_1), (Y_2, k_2))) \\
&= (A \xrightarrow{\widetilde{k}_2} FE'Y_2).
\end{aligned}
$$

Hence, the assignment $\alpha \mapsto \Omega(\alpha)$ yields a well-defined map

$$
\Omega\colon \mathrm{Nat}_{A\downarrow F,\mathcal{C}}(\mathrm{const}(B), F \circ \pi^A) \longrightarrow \mathrm{Nat}_{LA\downarrow G,\mathcal{D}}(\mathrm{const}(LB), G \circ \pi^{LA}).
$$

We want to prove that it renders the square (3.5) commutative, which means that for each morphism $u\colon B \to RLA$ in $\mathcal{C}$ and each object $(Y, k) \in \mathrm{Ob}(LA \downarrow G)$, the morphism $\Omega(\alpha)_{(Y,k)}\colon LB \to GY$ in $\mathcal{D}$ coincides with the composite $k \circ \varepsilon_{LA} \circ Lu$, where $\alpha$ denotes the natural transformation $\alpha := (\xi^A_{(X,f)} \circ u)_{(X,f)\in\mathrm{Ob}(A\downarrow F)}\colon \mathrm{const}(B) \Rightarrow F \circ \pi^A$. By naturality of $\varepsilon$, we have $k \circ \varepsilon_{LA} = \varepsilon_{GY} \circ LRk$, so we need to show that the following two morphisms $LB \to GY$ in $\mathcal{D}$ coincide:

$$
\Omega(\alpha)_{(Y,k)}\colon LB \xrightarrow{Lu} LRLA \xrightarrow{L\xi_{(E'Y,\widetilde{k}^A)}} LFE'Y \xrightarrow{L\chi_{E'Y}} LRGEE'Y \xrightarrow{LRG\omega_Y} LRGY \xrightarrow{\varepsilon_{GY}} GY
$$

and

$$
LB \xrightarrow{Lu} LRLA \xrightarrow{LRk} LRGY \xrightarrow{\varepsilon_{GY}} GY.
$$

Equivalently, we have to show that their right-adjuncts coincide, which are the following morphisms $B \to RGY$ in $\mathcal{C}$:

$$
B \xrightarrow{u} RLA \xrightarrow{\xi_{(E'Y,\widetilde{k}^A)}} FE'Y \xrightarrow{\chi_{E'Y}} RGEE'Y \xrightarrow{RG\omega_Y} RGY
$$

and

$$
B \xrightarrow{u} RLA \xrightarrow{Rk} RGY,
$$

respectively. We compute:

$$
(B \xrightarrow{u} RLA \xrightarrow{\xi_{(E'Y,\widetilde{k}^A)}} FE'Y \xrightarrow{\chi_{E'Y}} RGEE'Y \xrightarrow{RG\omega_Y} RGY)
$$

$$= (B \xrightarrow{u} RLA \xrightarrow{RL\widetilde{k}} RLFE'Y \xrightarrow{RL\chi_{E'Y}} RLRGEE'Y \xrightarrow{R\varepsilon_{GEE'Y}} RGEE'Y \xrightarrow{RG\omega_Y} RGY)$$

$$\begin{aligned} = (B \xrightarrow{u} RLA \xrightarrow{RL\eta_A} RLRLA \xrightarrow{RLRk} RLRGY \xrightarrow{RLRG\omega_Y^{-1}} RLRGEE'Y \xrightarrow{R\varepsilon_{GEE'Y}} RGEE'Y& \\ \xrightarrow{RG\omega_Y} RGY)& \end{aligned}$$

$$= (B \xrightarrow{u} RLA \xrightarrow{RL\eta_A} RLRLA \xrightarrow{R\varepsilon_{LA}} RLA \xrightarrow{Rk} RGY)$$

(naturality of $\varepsilon$)

$$= (B \xrightarrow{u} RLA \xrightarrow{Rk} RGY).$$

(left zigzag identity for $(L, R, \eta, \varepsilon)$)

This proves commutativity of the square (3.5).

We now show that the map $\Omega$ is bijective. Note that by commutativity of (3.5) and by surjectivity of the composite map $\mathcal{C}(B, RLA) \to \mathcal{D}(LB, LA) \to \mathrm{Nat}_{LA \downarrow G, \mathcal{D}}(\mathrm{const}(LB), G \circ \pi^{LA})$ sending $u$ to $(k \circ \varepsilon_{LA} \circ Lu)_{(Y,k) \in \mathrm{Ob}(LA \downarrow G)}$, the map $\Omega$ is surjective, so we only need to verify its injectivity. For this purpose, let $\alpha, \beta \colon \mathrm{const}(B) \Rightarrow F \circ \pi^A \colon A \downarrow F \to \mathcal{C}$ be any two natural transformations satisfying $\Omega(\alpha) = \Omega(\beta)$, that is, for every $(Y, k) \in \mathrm{Ob}(LA \downarrow G)$, the morphisms $\Omega(\alpha)_{(Y,k)}, \Omega(\beta)_{(Y,k)} \colon LB \to GY$ in $\mathcal{D}$ coincide, or equivalently, for every $(Y, k) \in \mathrm{Ob}(LA \downarrow G)$, their right-adjuncts in $\mathcal{C}$ coincide, which are the morphisms

$$B \xrightarrow{\alpha_{(E'Y, \widetilde{k})}} FE'Y \xrightarrow{\chi_{E'Y}} RGEE'Y \xrightarrow{RG\omega_Y} RGY$$

and

$$B \xrightarrow{\beta_{(E'Y, \widetilde{k})}} FE'Y \xrightarrow{\chi_{E'Y}} RGEE'Y \xrightarrow{RG\omega_Y} RGY,$$

respectively. Since $\chi_{E'Y}$ and $RG\omega_Y$ are isomorphisms, this implies that $\alpha_{(E'Y, \widetilde{k})} = \beta_{(E'Y, \widetilde{k})}$. To prove that $\alpha$ and $\beta$ agree for each component, let $(X, f)$ be an arbitrary object of $A \downarrow F$. We consider $EX \in \mathrm{Ob}(\mathcal{Y})$ and define $k \in \mathcal{D}(LA, GEX)$ to be the following composite morphism in $\mathcal{D}$:

$$k \colon LA \xrightarrow{Lf} LFX \xrightarrow{LF\vartheta_X} LFE'EX \xrightarrow{L\chi_{E'EX}} LRGEE'EX \xrightarrow{LRG\omega_{EX}} LRGEX \xrightarrow{\varepsilon_{GEX}} GEX,$$

which is the left-adjunct of $A \xrightarrow{f} FX \xrightarrow{F\vartheta_X} FE'EX \xrightarrow{\chi_{E'EX}} RGEE'EX \xrightarrow{RG\omega_{EX}} RGEX$ in $\mathcal{C}$. The pair $(EX, k)$ is an object of $LA \downarrow G$, so by above, the component morphisms $\alpha_{(E'EX, \widetilde{k})}, \beta_{(E'EX, \widetilde{k})} \colon B \to FE'EX$ in $\mathcal{C}$ are equal. The idea is to show that the isomorphism $\vartheta_X \colon X \to E'EX$ in $\mathcal{X}$ is a morphism in $A \downarrow F$ from $(X, f)$ to $(E'EX, \widetilde{k})$, that is, that the following triangle in $\mathcal{C}$ commutes:

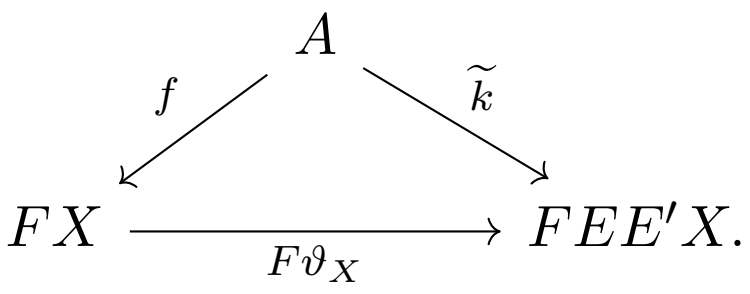

This is verified by the following computation:

$$(A \xrightarrow{\widetilde{k}} FEE'X) = (\underbrace{A \xrightarrow{\eta_A} LRA \xrightarrow{Rk} RGEX}_{\text{the right-adjunct of } k} \xrightarrow{RG\omega_{EX}^{-1}} RGEE'EX \xrightarrow{\chi_{E'EX}^{-1}} FE'EX)$$

$$
\begin{aligned}
&= (A \xrightarrow{f} FX \xrightarrow{F\vartheta_X} FE'EX \xrightarrow{\chi_{E'EX}} RGEE'EX \xrightarrow{RG\omega_{EX}} RGEX \\
&\qquad\qquad\qquad\qquad \xrightarrow{RG\omega_{EX}^{-1}} RGEE'EX \xrightarrow{\chi_{E'EX}^{-1}} FE'EX) \\
&= (A \xrightarrow{f} FX \xrightarrow{F\vartheta_X} FE'EX).
\end{aligned}
$$

By naturality of $\alpha, \beta\colon \operatorname{const}(B) \Rightarrow F \circ \pi^A$, we deduce commutativity of the triangles in $\mathcal{C}$ depicted below.

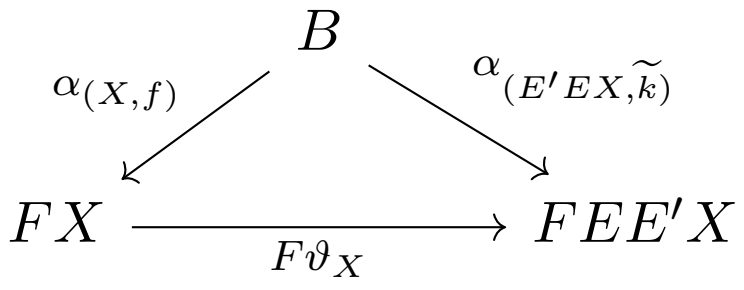

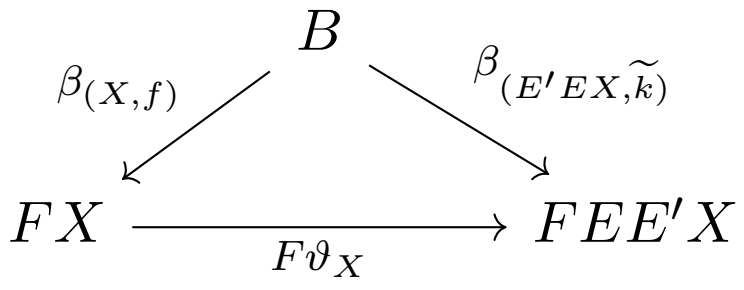

Since $\alpha_{(E'EX,\widetilde{k})} = \beta_{(EEX,\widetilde{k})}$ and since $F\vartheta_X$ is an isomorphism, we obtain the desired equality $\alpha_{(X,f)} = \beta_{(X,f)}$. Hence, the natural transformations $\alpha$ and $\beta$ coincide.

This shows that the map $\Omega$ is injective and thus bijective. By virtue of the commutative square (3.5), it follows that the top map of (3.5) is bijective, as well. We conclude that the cone $(RLA, \xi^A)$ over $F \circ \pi^A\colon A \downarrow F$ is a limit.

By Proposition 2.3, these limits of the functors $F \circ \pi^A$ for $A \in \operatorname{Ob}(\mathcal{C})$ induce a (pointwise) right Kan extension of $F$ along itself, name it $(\operatorname{Ran}_F F, \gamma)$. We want to show that the associated codensity monad $\operatorname{Cody}(F) = (\operatorname{Ran}_F F, \mu^{\mathrm{C}}, \eta^{\mathrm{C}})$ of $F$ is equal to the monad induced by the adjunction $(L, R, \eta, \varepsilon)$, that is, to the monad $(RL, R\varepsilon L, \eta)$.

**Claim 1.** *The endofunctors* $\operatorname{Ran}_F F, RL\colon \mathcal{C} \to \mathcal{C}$ *coincide.*

*Proof.* By construction, $\operatorname{Ran}_F F$ sends each $A \in \operatorname{Ob}(\mathcal{C})$ to the chosen limit object $RLA \in \operatorname{Ob}(\mathcal{C})$ of $F \circ \pi^A$ and each morphism $h\colon A \to B$ in $\mathcal{C}$ to the unique morphism $(\operatorname{Ran}_F F)h\colon RLA \to RLB$ in $\mathcal{C}$ such that for any $(X, f) \in \operatorname{Ob}(B \downarrow F)$, the triangle in $\mathcal{C}$ commutes, so it suffices to show that the morphism $RLh\colon RLA \to RLB$ in $\mathcal{C}$ renders this triangle also commutative. This follows from the definitions of $\xi^B_{(X,f)}$ and $\xi^A_{(X,fh)}$ and functoriality of $RL$:

$$
\begin{aligned}
&(RLA \xrightarrow{RLh} RLB \xrightarrow{\xi^B_{(X,f)}} FX) \\
&= (RLA \xrightarrow{RLh} RLB \xrightarrow{RLF} RLFX \xrightarrow{RL\chi_X} RLRGEX \xrightarrow{R\varepsilon_{GEX}} RGEX \xrightarrow{\chi_X^{-1}} FX) \\
&= (RLA \xrightarrow{RL(fh)} RLFX \xrightarrow{RL\chi_X} RLRGEX \xrightarrow{R\varepsilon_{GEX}} RGEX \xrightarrow{\chi_X^{-1}} FX) \\
&= (RLA \xrightarrow{\xi^A_{(X,fh)}} FX).
\end{aligned}
$$

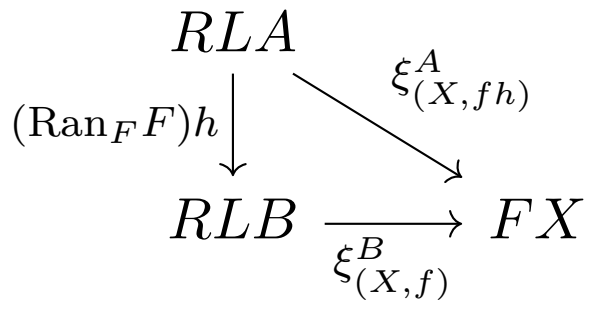

$\triangle$

**Claim 2.** *The natural transformations* $\mu^{\mathrm{C}}, R\varepsilon L\colon RLRL \Rightarrow RL$ *agree.*

*Proof.* By Lemma 2.7, $\mu^{\mathrm{C}}$ is uniquely determined by commutativity of the triangles in $\mathcal{C}$ for all $(X, f) \in \mathrm{Ob}(A \downarrow F)$, so we only need to show that $R\varepsilon L$ also satisfies this condition. In fact:

$$
\begin{aligned}
&(RLRLA \xrightarrow{\xi^{RLA}_{(X,\xi^A_{(X,f)})}} FX) \\
&= (RLRLA \xrightarrow{RL\xi^A_{(X,f)}} RLFX \xrightarrow{RL\chi_X} RLRGEX \xrightarrow{R\varepsilon_{GEX}} RGEX \xrightarrow{\chi_X^{-1}} FX) \\
&= (RLRLA \xrightarrow{RLRLf} RLRLFX \xrightarrow{RLRL\chi_X} RLRLRGEX \xrightarrow{RLR\varepsilon_{GEX}} RLRGEX \\
&\qquad\qquad\qquad\qquad \xrightarrow{R\varepsilon_{GEX}} RGEX \xrightarrow{\chi_X^{-1}} FX) \\
&= (RLRLA \xrightarrow{RLRLf} RLRLFX \xrightarrow{RLRL\chi_X} RLRLRGEX \xrightarrow{R\varepsilon_{LRGEX}} RLRGEX \\
&\text{(naturality of } \varepsilon) \qquad\qquad \xrightarrow{R\varepsilon_{GEX}} RGEX \xrightarrow{\chi_X^{-1}} FX) \\
&= (RLRLA \xrightarrow{R\varepsilon_{LA}} RLA \xrightarrow{\xi^A_{(X,f)}} FX).
\end{aligned}
$$

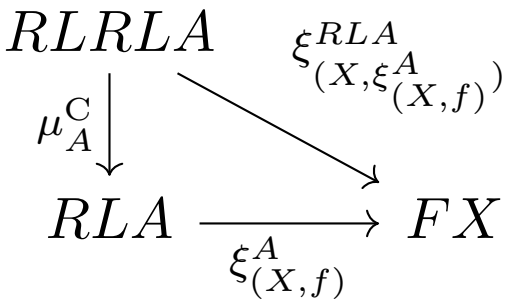

$\triangle$

**Claim 3.** *The natural transformations* $\eta^{\mathrm{C}}, \eta\colon \mathrm{id}_{\mathcal{C}} \Rightarrow RL$ *agree.*

*Proof.* Again by Lemma 2.7, $\eta^{\mathrm{C}}$ is uniquely determined by commutativity of the triangles in $\mathcal{C}$ for all $(X, f) \in \mathrm{Ob}(A \downarrow F)$, so it is sufficient to show that $\eta$ has the same property. Indeed:

$$
\begin{aligned}
&(A \xrightarrow{\eta_A} RLA \xrightarrow{\xi^A_{(X,f)}} FX) \\
&= (A \xrightarrow{\eta_A} RLA \xrightarrow{RLf} RLFX \xrightarrow{RL\chi_X} RLRLGEX \xrightarrow{R\varepsilon_{GEX}} RGEX \xrightarrow{\chi_X^{-1}} FX) \\
&= (A \xrightarrow{f} FX \xrightarrow{\chi_X} RGEX \xrightarrow{\eta_{RGEX}} RLRLGEX \xrightarrow{R\varepsilon_{GEX}} RGEX \xrightarrow{\chi_X^{-1}} FX) \\
&\text{(naturality of } \eta) \\
&= (A \xrightarrow{f} FX). \\
&\text{(right zigzag identity for } (L, R, \eta, \varepsilon))
\end{aligned}
$$

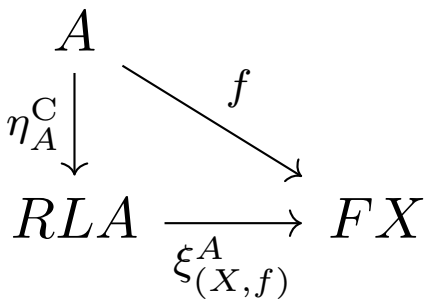

$\triangle$

We conclude that the monads $\mathrm{Cody}(F) = (\mathrm{Ran}_F F, \mu^{\mathrm{C}}, \eta^{\mathrm{C}})$ and $(RL, R\varepsilon L, \eta)$ coincide, which finishes the proof. $\square$

**Remark 3.6.** In the above proof of Theorem 3.3, we have constructed a specific limit $(RLA, \xi^A)$ of the functor $F \circ \pi^A \colon A \downarrow F \to \mathcal{C}$ for $A \in \mathrm{Ob}(\mathcal{C})$. Let us now describe the induced right Kan extension $(\mathrm{Ran}_F F, \gamma)$ of $F$ along itself, in the sense of Proposition 2.3. By Claim 1, the endofunctor $\mathrm{Ran}_F F \colon \mathcal{C} \to \mathcal{C}$ is the composite $RL$, and for every $X \in \mathrm{Ob}(\mathcal{X})$, the component of the natural transformation $\gamma \colon RLF \Rightarrow F \colon \mathcal{X} \to \mathcal{C}$ at $X$ is the leg of $(RLFX, \xi^{FX})$ at $(X, \mathrm{id}_{FX}) \in \mathrm{Ob}(FX \downarrow F)$, which, by construction of $\xi^{FX}$, is the following composite morphism in $\mathcal{C}$:

$$\gamma_X = \xi^{FX}_{(X,\mathrm{id}_{FX})} := RLFX \xrightarrow{RL\chi_X} RLRGEX \xrightarrow{R\varepsilon_{GEX}} RGEX \xrightarrow{\chi_X^{-1}} FX.$$

Thus, $\gamma$ is the composite natural transformation

$$\gamma \colon RLF \xRightarrow{RL\chi} RLRGE \xRightarrow{R\varepsilon GE} RGE \xRightarrow{\chi^{-1}} F.$$

In the following, we will give an alternative proof of Theorem 3.3, by showing directly that the functor $RL \colon \mathcal{C} \to \mathcal{C}$ together with the above natural transformation $\gamma$ is a right Kan extension of $F$ along itself whose associated codensity monad of $F$ coincides with $(RL, R\varepsilon L, \eta)$. The benefit of this second proof is that it comes along without the theory of limits. However, it will prove a slightly weaker version of the theorem since the proof will not show that the constructed right Kan extension is pointwise, which is in fact true by the previous proof of the theorem.

*Alternative proof of Theorem 3.3.* We show that the pair $(RL, \gamma)$ of the functor $RL \colon \mathcal{C} \to \mathcal{C}$ and the natural transformation

$$\gamma := \chi^{-1} \circ R\varepsilon GE \circ RL\chi \colon RLF \xRightarrow{RL\chi} RLRGE \xRightarrow{R\varepsilon GE} RGE \xRightarrow{\chi^{-1}} F \colon \mathcal{X} \to \mathcal{C}$$

is a right Kan extension of $F$ along itself, that is, that for any functor $K \colon \mathcal{C} \to \mathcal{C}$, the following map is bijective:

$$\begin{aligned} \mathrm{Nat}_{\mathcal{C},\mathcal{C}}(K, RL) &\longrightarrow \mathrm{Nat}_{\mathcal{X},\mathcal{C}}(KF, F) \\ \phi &\longmapsto \gamma \circ \phi F. \end{aligned}$$

Given a natural transformation $\alpha \colon KF \Rightarrow F \colon \mathcal{X} \to \mathcal{C}$ and an object $A \in \mathrm{Ob}(\mathcal{C})$, we will define $\phi_A \colon KA \to RLA$ as the right-adjunct of an appropriate morphism $LKA \to LA$ in $\mathcal{D}$.

By assumption, the functor $G \colon \mathcal{Y} \to \mathcal{D}$ is codense, so the object $LA \in \mathrm{Ob}(\mathcal{D})$ together with the family of the morphisms $k \colon LA \to GY$ for $(Y, k) \in \mathrm{Ob}(LA \downarrow G)$ is a limit of the functor $G \circ \pi^{LA} \colon LA \downarrow G \to \mathcal{D}$. By its universal property applied to the object $LKA \in \mathrm{Ob}(\mathcal{D})$, we have a bijective map

$$\begin{aligned} \mathcal{D}(LKA, LA) &\longrightarrow \mathrm{Nat}_{LA \downarrow G, \mathcal{D}}(\mathrm{const}(LKA), G \circ \pi^{LA}) \\ v &\longmapsto (k \circ v)_{(Y,k) \in \mathrm{Ob}(LA \downarrow G)}. \end{aligned} \tag{3.7}$$

The idea is to construct a natural transformation $\zeta \colon \mathrm{const}(LKA) \Rightarrow G \circ \pi^{LA}$. Again by assumption, the functor $E \colon \mathcal{X} \to \mathcal{Y}$ is an equivalence of categories, so by [Mac98, Theorem IV.4.1 (and the preceding paragraph)], $E$ is also part of an adjoint equivalence $(E, E', \vartheta, \omega)$, that is, an adjunction whose unit $\vartheta\colon \mathrm{id}_{\mathcal{X}} \Rightarrow E'E$ and counit $\varepsilon\colon EE' \Rightarrow \mathrm{id}_{\mathcal{Y}}$ are natural isomorphisms. Given $(Y, k) \in \mathrm{Ob}(LA \downarrow G)$, we define $\zeta_{(Y,k)} \in \mathcal{D}(LKA, GY)$ to be the image of $k \in \mathcal{D}(LA, GY)$ under the following composite map:

$$
\begin{aligned}
\mathcal{D}(LA, GY) &\xrightarrow{(-)^\sharp} \mathcal{C}(A, RGY) \xrightarrow{RG\omega_Y^{-1} \circ (-)} \mathcal{C}(A, RGEE'Y) \xrightarrow{\chi_{E'Y}^{-1} \circ (-)} \mathcal{C}(A, FE'Y) \\
&\xrightarrow{K} \mathcal{C}(KA, KFE'Y) \xrightarrow{\alpha_{E'Y} \circ (-)} \mathcal{C}(KA, FE'Y) \xrightarrow{\chi_{E'Y} \circ (-)} \mathcal{C}(KA, RGEE'Y) \\
&\xrightarrow{RG\omega_Y \circ (-)} \mathcal{C}(KA, RGY) \xrightarrow{(-)^\flat} \mathcal{D}(LKA, GY)
\end{aligned}
$$

where, similarly as before, the first map $(-)^\sharp$ takes every morphism $h\colon LA \to GY$ in $\mathcal{D}$ to its right-adjunct $h^\sharp \coloneqq Rh \circ \eta_A\colon A \to RGY$ in $\mathcal{C}$ and the last map $(-)^\flat$ takes every morphism $h\colon KA \to RGY$ in $\mathcal{C}$ to its left-adjunct $h^\flat \coloneqq \varepsilon_{GY} \circ Lh\colon LKA \to GY$ in $\mathcal{D}$. Thus, $\zeta_{(Y,k)}\colon LKA \to GY$ is the following composite morphism in $\mathcal{D}$:

$$
\begin{aligned}
\zeta_{(Y,k)}\colon LKA &\xrightarrow{LK\eta_A} LKRLA \xrightarrow{LKRk} LKRGY \xrightarrow{LKRG\omega_Y^{-1}} LKRGEE'Y \xrightarrow{LK\chi_{E'Y}^{-1}} LKFE'Y \\
&\xrightarrow{L\alpha_{E'Y}} LFE'Y \xrightarrow{L\chi_{E'Y}} LRGEE'Y \xrightarrow{LRG\omega_Y} LRGY \xrightarrow{\varepsilon_{GY}} GY.
\end{aligned}
$$

We want to show that the family $\zeta$ of these morphisms is a natural transformation of shape $\zeta\colon \mathrm{const}(LKA) \Rightarrow G \circ \pi^{LA}$, which means that for any morphism $v\colon (Y_1, k_1) \to (Y_2, k_2)$ in $LA \downarrow G$, the triangle

$$
\begin{array}{ccc}
& LKA & \\
{\scriptstyle \zeta_{(Y_1,k_1)}} \swarrow & & \searrow {\scriptstyle \zeta_{(Y_2,k_2)}} \\
GY_1 & \xrightarrow[Gv]{\qquad\qquad} & GY_2
\end{array}
$$

in $\mathcal{D}$ commutes. We compute:

$$
\begin{aligned}
&(LKA \xrightarrow{\zeta_{(Y_1,k_1)}} GY_1 \xrightarrow{Gv} GY_2) \\
&= (LKA \xrightarrow{LK\eta_A} LKRLA \xrightarrow{LKRk_1} LKRGY_1 \xrightarrow{LKRG\omega_{Y_1}^{-1}} LKRGEE'Y_1 \xrightarrow{LK\chi_{E'Y_1}^{-1}} LKFE'Y_1 \\
&\qquad\qquad \xrightarrow{L\alpha_{E'Y_1}} LFE'Y_1 \xrightarrow{L\chi_{E'Y_1}} LRGEE'Y_1 \xrightarrow{LRG\omega_{Y_1}} LRGY_1 \xrightarrow{\varepsilon_{GY_1}} GY_1 \xrightarrow{Gv} GY_2) \\
&= (LKA \xrightarrow{LK\eta_A} LKRLA \xrightarrow{LKRk_1} LKRGY_1 \xrightarrow{LKRG\omega_{Y_1}^{-1}} LKRGEE'Y_1 \xrightarrow{LK\chi_{E'Y_1}^{-1}} LKFE'Y_1 \\
&\text{(naturality of } \varepsilon) \\
&\qquad\qquad \xrightarrow{L\alpha_{E'Y_1}} LFE'Y_1 \xrightarrow{L\chi_{E'Y_1}} LRGEE'Y_1 \xrightarrow{LRG\omega_{Y_1}} LRGY_1 \xrightarrow{LRGv} LRGY_2 \xrightarrow{\varepsilon_{GY_2}} GY_2) \\
&= (LKA \xrightarrow{LK\eta_A} LKRLA \xrightarrow{LKRk_1} LKRGY_1 \xrightarrow{LKRGv} LKRGY_2 \xrightarrow{LKRG\omega_{Y_2}^{-1}} LKRGEE'Y_2 \\
&\text{(naturality of } RG\omega \circ \chi E' \circ \alpha E' \circ K\chi^{-1}E' \circ KRG\omega^{-1}) \\
&\qquad \xrightarrow{LK\chi_{E'Y_2^{-1}}} LKFE'Y_2 \xrightarrow{L\alpha_{E'Y_2}} LFE'Y_2 \xrightarrow{L\chi_{E'Y_2}} LRGEE'Y_2 \xrightarrow{LRG\omega_{Y_2}} LRGY_2 \xrightarrow{\varepsilon_{GY_2}} GY_2) \\
&= (LKA \xrightarrow{LK\eta_A} LKRLA \xrightarrow{LKRk_2} LKRGY_2 \xrightarrow{LKRG\omega_{Y_2}^{-1}} LKRGEE'Y_2 \xrightarrow{LK\chi_{E'Y_2^{-1}}} LKFE'Y_2 \\
&(Gv \circ k_1 = k_2 \text{ since } v \in (LA \downarrow G)((Y_1, k_1), (Y_2, k_2)))
\end{aligned}
$$

$$
\begin{aligned}
&\qquad\qquad\qquad \xrightarrow{L\alpha_{E'Y_2}} LFE'Y_2 \xrightarrow{L\chi_{E'Y_2}} LRGEE'Y_2 \xrightarrow{LRG\omega_{Y_2}} LRGY_2 \xrightarrow{\varepsilon_{GY_2}} GY_2) \\
&= (LKA \xrightarrow{\zeta_{(Y_2,k_2)}} GY_2).
\end{aligned}
$$

We define $\phi_A \in \mathcal{C}(KA, RLA)$ to be the right-adjunct of the preimage of the natural transformation $\zeta$ under the bijection (3.7), that is, the left-adjunct $\varepsilon_{LA} \circ L\phi_A$ of $\phi_A$ is the unique morphism $LKA \to LA$ in $\mathcal{D}$ such that for any $(Y, k) \in \mathrm{Ob}(LA \downarrow G)$, we have $k \circ (\varepsilon_{LA} \circ L\phi_A) = \zeta_{(Y,k)}$, that is, the following square in $\mathcal{D}$ commutes:

$$
\begin{array}{ccc}
LKA & \xrightarrow{\zeta_{(Y,k)}} & GY \\
{\scriptstyle L\phi_A}\big\downarrow & & \big\uparrow{\scriptstyle k} \\
LRLA & \xrightarrow[\varepsilon_{LA}]{} & LA.
\end{array}
\tag{3.8}
$$

To prove that the family $\phi$ of these morphisms $\phi_A$ is a natural transformation $\phi\colon K \Rightarrow RL$, we need to verify commutativity of the square in $\mathcal{C}$

$$
\begin{array}{ccc}
KA & \xrightarrow{Kh} & KB \\
{\scriptstyle \phi_A}\big\downarrow & & \big\downarrow{\scriptstyle \phi_B} \\
RLA & \xrightarrow[RLh]{} & RLB.
\end{array}
$$

Equivalently, we need to show that the left-adjuncts of the two composites coincide, which are the morphisms

$$(LKA \xrightarrow{L\phi_A} LRLA \xrightarrow{LRLh} LRLB \xrightarrow{\varepsilon_{LB}} LB)$$

and

$$(LKA \xrightarrow{LKh} LKB \xrightarrow{L\phi_B} LRLB \xrightarrow{\varepsilon_{LB}} LB)$$

in $\mathcal{D}$, respectively. By codensity of the functor $G\colon \mathcal{Y} \to \mathcal{D}$, the pair $(LB, (k)_{(Y,k)\in\mathrm{Ob}(LB\downarrow G)})$ is a limit of $G \circ \pi^B$, so by its universal property applied to the object $LKA$, the following map is bijective:

$$
\begin{aligned}
\mathcal{D}(LKA, LB) &\longrightarrow \mathrm{Nat}_{LB\downarrow G,\mathcal{D}}(\mathrm{const}(LKA), G \circ \pi^{LB}) \\
v &\longmapsto (k \circ v)_{(Y,k)\in\mathrm{Ob}(LB\downarrow G)}.
\end{aligned}
$$

Therefore, the two above left-adjuncts coincide if and only if their images under this bijection are equal, which means that for each $(Y, k) \in \mathrm{Ob}(LB \downarrow G)$, their post-composites with $k\colon LB \to GY$ agree. We have:

$$
\begin{aligned}
&(LKA \xrightarrow{L\phi_A} LRLA \xrightarrow{LRLh} LRLB \xrightarrow{\varepsilon_{LB}} LB \xrightarrow{k} GY) \\
&\qquad\qquad = (LKA \xrightarrow{L\phi_A} LRLA \xrightarrow{\varepsilon_{LA}} LA \xrightarrow{Lh} LB \xrightarrow{k} GY) = (LKA \xrightarrow{\zeta_{(Y,k\circ Lh)}} GY),
\end{aligned}
$$

by naturality of $\varepsilon$ and commutativity of the square (3.8) for $(Y, k \circ Lh) \in \mathrm{Ob}(LA \downarrow G)$, and

$$(LKA \xrightarrow{LKh} LKB \xrightarrow{L\phi_B} LRLB \xrightarrow{\varepsilon_{LB}} LB \xrightarrow{k} GY) = (LKA \xrightarrow{LKh} LKB \xrightarrow{\zeta_{(Y,k)}} GY),$$

by commutativity of (3.8) for $(Y, k) \in \mathrm{Ob}(LB \downarrow G)$. Hence, it suffices to prove equality of the

morphisms

$$LKA \xrightarrow{\zeta_{(Y,k\circ Lh)}} GY \qquad \text{and} \qquad LKA \xrightarrow{LKh} LKB \xrightarrow{\zeta_{(Y,k)}} GY$$

in $\mathcal{D}$, or equivalently, of their right-adjuncts $KA \to RGY$ in $\mathcal{C}$, which are

$$RG\omega_Y \circ \chi_{E'Y} \circ \alpha_{E'Y} \circ K(\chi_{E'Y}^{-1} \circ RG\omega_Y^{-1} \circ Rk \circ RLh \circ \eta_A)$$

and

$$RG\omega_Y \circ \chi_{E'Y} \circ \alpha_{E'Y} \circ K(\chi_{E'Y}^{-1} \circ RG\omega_Y^{-1} \circ Rk \circ \eta_B \circ h,$$

respectively. This latter condition immediately follows from naturality of $\eta$, so by the foregoing observations, we may conclude that $\phi$ is a natural transformation $\phi\colon K \Rightarrow RL$.

We claim that the composite $\gamma \circ \phi F\colon KF \Rightarrow F$ is the given natural transformation $\alpha$. Given any $X \in \mathrm{Ob}(\mathcal{X})$, we observe:

$$
\begin{aligned}
&(KFX \xrightarrow{\phi_{FX}} RLFX \xrightarrow{\gamma_X} FX) \\
&= (KFX \xrightarrow{\phi_{FX}} RLFX \xrightarrow{RL\chi_X} RLRGEX \xrightarrow{R\varepsilon_{GEX}} RGEX \xrightarrow{\chi_X^{-1}} FX) \\
&= (KFX \xrightarrow{K\chi_X} KRGEX \xrightarrow{\phi_{RGEX}} RLRGEX \xrightarrow{R\varepsilon_{GEX}} RGEX \xrightarrow{\chi_X^{-1}} FX), \\
&\text{(naturality of } \phi\text{)}
\end{aligned}
$$

so $\gamma_X \circ \phi_{FX}$ is equal to $\alpha_X$ if and only if the following composite morphisms in $\mathcal{C}$ coincide:

$$KRGEX \xrightarrow{\phi_{RGEX}} RLRGEX \xrightarrow{R\varepsilon_{GEX}} RGEX$$

and

$$KRGEX \xrightarrow{K\chi_X^{-1}} KFX \xrightarrow{\alpha_X} FX \xrightarrow{\chi_X} RGEX.$$

We show that their left-adjuncts $LKRGEX \to GEX$ in $\mathcal{D}$ coincide:

$$
\begin{aligned}
&(LKRGEX \xrightarrow{L\phi_{RGEX}} LRLRGEX \xrightarrow{LR\varepsilon_{GEX}} LRGEX \xrightarrow{\varepsilon_{GEX}} GEX) \\
&= (LKRGEX \xrightarrow{L\phi_{RGEX}} LRLRGEX \xrightarrow{\varepsilon_{LRGEX}} LRGEX \xrightarrow{\varepsilon_{GEX}} GEX) \\
&\text{(naturality of } \varepsilon\text{)} \\
&= (LKRGEX \xrightarrow{\zeta_{(EX,\varepsilon_{GEX})}} GEX) \\
&\text{(commutativity of (3.8) for } (EX, \varepsilon_{GEX}) \in \mathrm{Ob}(LRGEX \downarrow G)\text{)} \\
&= (LKRGEX \xrightarrow{LK\eta_{RGEX}} LKRLRGEX \xrightarrow{LKR\varepsilon_{GEX}} LKRGEX \\
&\qquad \xrightarrow{LKRG\omega_{EX}^{-1}} LKRGEE'EX \xrightarrow{LK\chi_{E'EX}^{-1}} LKFE'EX \xrightarrow{L\alpha_{E'EX}} LFE'EX \\
&\qquad\qquad\qquad\qquad \xrightarrow{L\chi_{E'EX}} LRGEE'EX \xrightarrow{LRG\omega_{EX}} LRGEX \xrightarrow{\varepsilon_{GEX}} GEX) \\
&= (LKRGEX \xrightarrow{LKRG\omega_{EX}^{-1}} LKRGEE'EX \xrightarrow{LK\chi_{E'EX}^{-1}} LKFE'EX \xrightarrow{L\alpha_{E'EX}} LFE'EX \\
&\text{(right zigzag identity for } (L, R, \eta, \varepsilon)\text{)} \\
&\qquad\qquad\qquad\qquad \xrightarrow{L\chi_{E'EX}} LRGEE'EX \xrightarrow{LRG\omega_{EX}} LRGEX \xrightarrow{\varepsilon_{GEX}} GEX) \\
&= (LKRGEX \xrightarrow{LKRG\omega_{EX}^{-1}} LKRGEE'EX \xrightarrow{LKRGE\vartheta_X^{-1}} LKRGEX \\
&\text{(left zigzag identity for the \textit{adjoint} equivalence } (E, E', \vartheta, \omega)\text{)}
\end{aligned}
$$

$$
\begin{aligned}
&\qquad \xrightarrow{LKRGE\vartheta_X} LKRGEE'EX \xrightarrow{LK\chi^{-1}_{E'EX}} LKFE'EX \xrightarrow{L\alpha_{E'EX}} LFE'EX \\
&\qquad\qquad\qquad\qquad \xrightarrow{L\chi_{E'EX}} LRGEE'EX \xrightarrow{LRG\omega_{EX}} LRGEX \xrightarrow{\varepsilon_{GEX}} GEX) \\
&= (LKRGEX \xrightarrow{LK\chi^{-1}_X} LKFX \xrightarrow{L\alpha_X} LFX \xrightarrow{L\chi_X} LRGEX \xrightarrow{LRGE\vartheta_X} LRGEE'EX \\
&\text{(naturality of } \chi \circ \alpha \circ K\chi^{-1}) \qquad\qquad\qquad \xrightarrow{LRG\omega_{EX}} LRGEX \xrightarrow{\varepsilon_{GEX}} GEX) \\
&= (LKRGEX \xrightarrow{LK\chi^{-1}_X} LKFX \xrightarrow{L\alpha_X} LFX \xrightarrow{L\chi_X} LRGEX \xrightarrow{\varepsilon_{GEX}} GEX). \\
&\text{(left zigzag identity for } (E, E', \vartheta, \omega))
\end{aligned}
$$

We deduce that the natural transformation $\gamma \circ \phi F \colon KF \Rightarrow F$ coincides with $\alpha$. To prove uniqueness of $\phi$, let $\psi \colon K \Rightarrow RL \colon \mathcal{C} \to \mathcal{C}$ be any natural transformation satisfying $\gamma \circ \psi F = \alpha$. Given $A \in \mathrm{Ob}(\mathcal{C})$, we have $\phi_A = \psi_A$ if and only if the left-adjuncts $LKA \to LA$ of $\phi_A$ and $\psi_A$ in $\mathcal{D}$ are equal. By bijectivity of the map (3.7), it suffices to show that for each $(Y, k) \in \mathrm{Ob}(LA \downarrow G)$, the following composite morphisms in $\mathcal{D}$ are equal:

$$
(LKA \xrightarrow{L\phi_A} LRLA \xrightarrow{\varepsilon_{LA}} LA \xrightarrow{k} GY) \overset{(3.8)}{=} (LKA \xrightarrow{\zeta_{(Y,k)}} GY)
$$

and

$$
LKA \xrightarrow{L\psi_A} LRLA \xrightarrow{\varepsilon_{LA}} LA \xrightarrow{k} GY.
$$

We want to show that their right-adjuncts in $\mathcal{C}$ coincide, which are the morphisms

$$
\begin{aligned}
KA \xrightarrow{K\eta_A} KRLA \xrightarrow{KRk} KRGY \xrightarrow{KRG\omega^{-1}_Y} KRGEE'Y \xrightarrow{K\chi^{-1}_{E'Y}} KFE'Y \xrightarrow{\alpha_{E'Y}} FE'Y \\
\xrightarrow{\chi_{E'Y}} RGEE'Y \xrightarrow{RG\omega_Y} RGY
\end{aligned}
$$

(by construction of $\zeta_{(Y, k \circ Lh)}$) and

$$
KA \xrightarrow{\eta_{KA}} RLKA \xrightarrow{RL\psi_A} RLRLA \xrightarrow{R\varepsilon_{LA}} LRA \xrightarrow{Rk} RGY,
$$

respectively. To this end, we compute:

$$
\begin{aligned}
&(KA \xrightarrow{K\eta_A} KRLA \xrightarrow{KRk} KRGY \xrightarrow{KRG\omega^{-1}_Y} KRGEE'Y \xrightarrow{K\chi^{-1}_{E'Y}} KFE'Y \xrightarrow{\alpha_{E'Y}} FE'Y \\
&\qquad\qquad\qquad\qquad\qquad\qquad \xrightarrow{\chi_{E'Y}} RGEE'Y \xrightarrow{RG\omega_Y} RGY) \\
&= (KA \xrightarrow{K\eta_A} KRLA \xrightarrow{KRk} KRGY \xrightarrow{KRG\omega^{-1}_Y} KRGEE'Y \xrightarrow{K\chi^{-1}_{E'Y}} KFE'Y \\
&\text{(assumption on } \psi) \qquad \xrightarrow{\psi_{FE'Y}} RLFE'Y \xrightarrow{\gamma_{E'Y}} FE'Y \xrightarrow{\chi_{E'Y}} RGEE'Y \xrightarrow{RG\omega_Y} RGY) \\
&= (KA \xrightarrow{\psi_A} RLA \xrightarrow{RL\eta_A} RLRLA \xrightarrow{RLRk} RLRGY \xrightarrow{RLRG\omega^{-1}_Y} RLRGEE'Y \\
&\text{(naturality of } \psi) \qquad \xrightarrow{RL\chi^{-1}_{E'Y}} RLFE'Y \xrightarrow{\gamma_{E'Y}} FE'Y \xrightarrow{\chi_{E'Y}} RGEE'Y \xrightarrow{RG\omega_Y} RGY) \\
&= (KA \xrightarrow{\psi_A} RLA \xrightarrow{RL\eta_A} RLRLA \xrightarrow{RLRk} RLRGY \xrightarrow{RLRG\omega^{-1}_Y} RLRGEE'Y \\
&\qquad\qquad\qquad\qquad\qquad\qquad \xrightarrow{R\varepsilon_{GEE'Y}} RGEE'Y \xrightarrow{RG\omega_Y} RGY) \\
&= (KA \xrightarrow{\psi_A} RLA \xrightarrow{RL\eta_A} RLRLA \xrightarrow{R\varepsilon_{LA}} RLA \xrightarrow{Rk} RGY)
\end{aligned}
$$

(naturality of $\varepsilon$)

$$= (KA \xrightarrow{\psi_A} RLA \xrightarrow{Rk} RGY)$$

(left zigzag identity for $(L, R, \eta, \varepsilon)$)

$$(KA \xrightarrow{\psi_A} RLA \xrightarrow{\eta_{RLA}} RLRLA \xrightarrow{R\varepsilon_{LA}} RLA \xrightarrow{Rk} RGY)$$

(right zigzag identity for $(L, R, \eta, \varepsilon)$)

$$= (KA \xrightarrow{\eta_{KA}} RLKA \xrightarrow{RL\psi_A} RLRLA \xrightarrow{R\varepsilon_{LA}} LRA \xrightarrow{Rk} RGY).$$

(naturality of $\eta$)

By the preliminary observations, we thus have $\phi = \psi$, as natural transformations $K \Rightarrow RL$. We may conclude that the map $\mathrm{Nat}_{\mathcal{C},\mathcal{C}}(K, RL) \to \mathrm{Nat}_{\mathcal{X},\mathcal{C}}(KF, F)$ given by $\phi \mapsto \gamma \circ \phi F$ is bijective, which proves that the functor $RL\colon \mathcal{C} \to \mathcal{C}$ and the natural transformation $\gamma\colon RLF \Rightarrow F\colon \mathcal{X} \to \mathcal{C}$ form a right Kan extension of the functor $F$ along itself.

It remains to show that the induced codensity monad $\mathrm{Cody}(F) = (RL, \mu^{\mathrm{C}}, \eta^{\mathrm{C}})$ of $F$ and the monad $(RL, R\varepsilon L, \eta)$ induced by the adjunction $(L, R, \eta, \varepsilon)$ are the same. By construction of $\mu^{\mathrm{C}}$, to verify the equality $\mu^{\mathrm{C}} = R\varepsilon L$, it suffices to show that for each $X \in \mathrm{Ob}(\mathcal{X})$, the following square in $\mathcal{C}$ commutes:

$$\begin{array}{ccc}
RLRLFX & \xrightarrow{R\varepsilon_{LFX}} & RLFX \\
{\scriptstyle RL\gamma_X}\big\downarrow & & \big\downarrow{\scriptstyle \gamma_X} \\
RLFX & \xrightarrow[\gamma_X]{} & FX.
\end{array}$$

We have:

$$\begin{aligned}
&(RLRLFX \xrightarrow{RL\gamma_Y} RLFY \xrightarrow{\gamma_X} FX) \\
&= (RLRLFX \xrightarrow{RLRL\chi_X} RLRLRGEX \xrightarrow{RLR\varepsilon_{GEX}} RLRGEX \xrightarrow{R\varepsilon_{GEX}} RGEX \xrightarrow{\chi_X^{-1}} FX) \\
&= (RLRLFX \xrightarrow{R\varepsilon_{LFX}} RLFX \xrightarrow{RL\chi_X} RLRGEX \xrightarrow{R\varepsilon_{GEX}} RGEX \xrightarrow{\chi_X^{-1}} FX)
\end{aligned}$$

(naturality of $\varepsilon$)

$$= (RLRLFX \xrightarrow{R\varepsilon_{LFX}} RLFX \xrightarrow{\gamma_X} FX),$$

and hence, $\mu^{\mathrm{C}} = R\varepsilon L$. By construction of $\eta^{\mathrm{C}}$, to verify the equality $\eta^{\mathrm{C}} = \eta$, it is enough to show that for every $X \in \mathrm{Ob}(\mathcal{X})$, the following triangle in $\mathcal{C}$ commutes:

$$\begin{array}{ccc}
FX & \xrightarrow{\eta_{FX}} & RLFX \\
& {\scriptstyle \mathrm{id}_{FX}}\searrow & \big\downarrow{\scriptstyle \gamma_X} \\
& & FX.
\end{array}$$

We have:

$$\begin{aligned}
&(FX \xrightarrow{\eta_{FX}} RLFX \xrightarrow{\gamma_X} FX) \\
&= (FX \xrightarrow{\eta_{FX}} RLFX \xrightarrow{RL\chi_X} RLRGEX \xrightarrow{R\varepsilon_{GEX}} RGEX \xrightarrow{\chi_X^{-1}} FX) \\
&= (FX \xrightarrow{\chi_X} RGEX \xrightarrow{\eta_{RGEX}} RLRGEX \xrightarrow{R\varepsilon_{GEX}} RGEX \xrightarrow{\chi_X^{-1}} FX)
\end{aligned}$$

(naturality of $\eta$)

$$= (FX \xrightarrow{\mathrm{id}_{FX}} FX),$$

(right zigzag identity for $(L, R, \eta, \varepsilon)$)

so $\eta^{\mathrm{C}} = \eta$. We therefore have an equality of monads $\mathrm{Cody}(F) = (RL, \mu^{\mathrm{C}}, \eta^{\mathrm{C}}) = (RL, R\varepsilon L, \eta)$ on $\mathcal{C}$. Since the chosen right Kan extension $(RL, \gamma)$ of $F$ is the same as in the previous proof, it is a pointwise Kan extension. □

**Declaration of AI usage.** Generative AI technology was solely used for occasional minor notational and linguistic refinement.